\documentclass[letterpaper,11pt]{amsart}
\usepackage{amsmath}
\usepackage{amssymb}
\usepackage{amscd}
\usepackage{amsthm}
\usepackage{enumerate}
\usepackage{fullpage}
\usepackage{mathrsfs}
\usepackage{setspace}
\usepackage{mathtools}
\usepackage{xcolor}
\usepackage{comment}
\usepackage[all]{xy}
\usepackage{url}
\usepackage[colorlinks=true,linkcolor=blue,breaklinks,pagebackref]{hyperref}
\usepackage[lite,abbrev,alphabetic]{amsrefs}
\usepackage[poorman]{cleveref}
\usepackage{bbm}

\theoremstyle{definition}
\newtheorem{definition}{Definition}[section]

\theoremstyle{plain}
\newtheorem{theorem}[definition]{Theorem}
\newtheorem{proposition}[definition]{Proposition}
\newtheorem{lemma}[definition]{Lemma}
\newtheorem{corollary}[definition]{Corollary}

\newtheorem*{theorem*}{Theorem}

\theoremstyle{remark}
\newtheorem{remark}[definition]{Remark}

\crefname{theorem}{Theorem}{Theorems}
\crefname{proposition}{Proposition}{Propositions}
\crefname{lemma}{Lemma}{Lemmas}
\crefname{corollary}{Corollary}{Corollaries}
\crefname{conjecture}{Conjecture}{Conjectures}
\crefname{hypothesis}{Hypothesis}{Hypotheses}
\crefname{remark}{Remark}{Remarks}
\crefname{condition}{Condition}{Conditions}
\crefname{example}{Example}{Examples}

\def\C{\mathbb{C}}
\def\R{\mathbb{R}}
\def\Q{\mathbb{Q}}
\def\Z{\mathbb{Z}}

\def\GL{\mathrm{GL}}

\def\SL{\mathrm{SL}}

\def\inf{\infty}

\def\bs{\backslash}

\DeclareMathOperator{\im}{Im}

\DeclareMathOperator{\Sym}{Sym}

\newcommand{\fH}{\mathfrak{H}}

\newcommand{\bT}{\mathbb{T}}

\newcommand{\cG}{\mathcal{G}}

\newcommand{\cS}{\mathcal{S}}

\newcommand{\new}{\mathrm{new}}

\newcommand{\gd}{g_{\Delta}}

\newcommand{\gf}{g_F}
\newcommand{\gp}{g_{\Delta}^{\perp}}

\newcommand{\kro}[2]{\left( \frac{#1}{#2} \right) }

\newcommand{\mat}[4]{\left(\begin{matrix} #1 & #2 \\ #3 & #4 \end{matrix}\right)}
\newcommand{\smallmat}[4]{\left(\begin{smallmatrix} #1 & #2 \\ #3 & #4 \end{smallmatrix}\right)}

\numberwithin{equation}{section}

\title{Rankin-Cohen Brackets and linear relations in the Kohnen plus space}

\author[M. Chida]{Masataka CHIDA}
\address{Masataka Chida, School of Science and Technology for Future Life, Tokyo Denki University,
5 Senju Asahi-cho, Adachi-ku, Tokyo 120-8551, Japan}
\email{chida@mail.dendai.ac.jp}

\author[S. Purkait]{Soma Purkait}
\address{Soma Purkait,
Department of Mathematics
Institute of Science Tokyo,
2-12-1 Ookayama Meguro-ku,
Tokyo 152-8550,
Japan}
\email{purkait.s.b54d@m.isct.ac.jp}

\author[S. Wakatsuki]{Satoshi Wakatsuki}
\address{Satoshi Wakatsuki, Faculty of Mathematics and Physics, Institute of Science and Engineering, Kanazawa University, Kakumamachi, Kanazawa, Ishikawa, 920-1192, Japan}
\email{wakatsuk@staff.kanazawa-u.ac.jp}
\date{\today}

\begin{document}

\begin{abstract}
We extend the Rankin--Cohen bracket identities of
Choie--Kohnen--Zhang from level $4$ to level $4M$,  where $M$
is an arbitrary odd positive integer.
We evaluate the Petersson inner
product of a cusp form in the Kohnen plus space of level $4M$
with a Rankin--Cohen bracket
involving the classical theta series and an integral-weight
Poincar\'e series of level $M$.
As a consequence, we express a weighted sum of Rankin--Cohen
brackets in terms of an orthogonal basis of the Kohnen plus
space. Applying the first Shimura map yields a corresponding
identity in integral weight.
We illustrate our results in weight $13/2$ and level $12$,
where we determine the oldform contribution explicitly and
evaluate certain infinite sums of Fourier coefficients in
terms of special values of $L$-functions.
\end{abstract}

\maketitle

\tableofcontents

\section{Introduction}\label{sec:introduction}

Rankin--Cohen brackets give a natural way to construct modular forms of
higher weight from modular forms of lower weights.  In
\cite{CKZ24}, Choie, Kohnen, and Zhang studied brackets involving the
classical theta series and related them, through the Shimura
correspondence, to Rankin--Cohen brackets of integral-weight Hecke
eigenforms. They also obtained explicit linear relations in both
half-integral and integral weight.

The purpose of this paper is to generalize
\cite{CKZ24}*{Proposition~2.3 and Theorem~2.4}
from level $4$ to level $4M$, where $M$ is an arbitrary odd positive
integer. We also obtain an analogue of \cite{CKZ24}*{Corollary~2.5}
in terms of the first Shimura map. We work with trivial Nebentypus
in both integral and half-integral weight; in half-integral weight
this means that Shimura's standard multiplier is understood.

At higher level, the coset decomposition of
$\Gamma_0(4M)\backslash\Gamma_0(M)$ introduces conjugates of this
multiplier. We therefore record the required conjugation formulas and
the associated cusp parameters before carrying out the inner-product
calculation.

Another important ingredient in our argument is the self-adjoint
involution $\widetilde W_4$ on the space of half-integral weight cusp
forms of level $4M$, with the normalization of Baruch and Purkait
in \cite{BP20}. We use the characterization of the Kohnen plus space
in terms of $\widetilde W_4U_4$ to relate the Petersson inner products
$\langle f,[\theta,g(4z)]_\nu\rangle$ and
$\langle U_4f,[\theta,g]_\nu\rangle$.
This relation, established in Proposition~\ref{prop4.4}, plays a
crucial role in the proof of our main inner-product formula.

For even $k\geq4$, $\nu\in\Z_{\geq0}$ and $m\in\Z_{>0}$,
Proposition~\ref{prop:generalizationProp2.3ofCKZ} evaluates
\[
 \bigl\langle f,
 [\theta,P_{k,m}^{\Gamma_0(M)}(4z)]_\nu\bigr\rangle
\]
in terms of the Fourier coefficients of
$f\in S^+_{k+\frac12+2\nu}(\Gamma_0(4M))$ at the indices $4m+n^2$,
$n\in\Z$. The proof separates the six cosets into three types and uses
the conjugated multiplier systems to apply Zagier's formula
(Proposition~\ref{prop:CKZ2.2}) at the appropriate cusps.

Combining this inner-product formula with the spectral expansion of the
integral-weight Poincar\'e series, we obtain
Theorem~\ref{thm:CKZ2.4-level-M}. It expresses a weighted sum of the
forms $[\theta,f_j(4z)]_\nu$ in an orthogonal basis $\{g_r\}$ of the
Kohnen plus space, with coefficients given explicitly in terms of the
Fourier coefficient sums $\ell_\nu(g_r,m)$.
Applying the first Shimura map yields Corollary~\ref{cor:CKZ2.5-level-M}.
We retain this identity in Shimura-map form because the Poincar\'e
series and the resulting theta bracket need not lie in the corresponding
newspaces. 

Section~\ref{sec:setup} fixes the notation for modular forms and
Shimura's multiplier. Section~\ref{sec:conjugated-multipliers} develops
the conjugated multiplier systems needed later.
Section~\ref{sec:bracket-shimura} recalls Rankin--Cohen brackets and
the first Shimura map, and Section~\ref{sec:poincare} treats
Poincar\'e series. The main calculation and its consequences appear
in Section~\ref{sec:main-results}.

Section~\ref{sec:rc-level12-example} illustrates the oldform contribution
at level $12$. For the normalized newform $f$ of weight $6$ and level
$3$, we show that $\theta(z)f(4z)$ has a nonzero oldform component in
$S^+_{13/2}(\Gamma_0(12))$. We also evaluate the Fourier coefficient
sums $\ell_0(g,m)$ in terms of special values of $L$-functions.
We leave further arithmetic applications of the first Shimura map
and the extension of the later results of \cite{CKZ24} to level $4M$
for future work.

\medskip
\noindent
{\bf Acknowledgment:}
The first author is partially supported by JSPS Grant-in-Aid for Scientific Research (C) No.23K03038.
The third author is partially supported by JSPS Grant-in-Aid for Challenging Research (Exploratory) No.26K22252.

\medskip
\noindent
{\bf AI disclosure}: The authors used ChatGPT (OpenAI) to proofread the manuscript. In particular, ChatGPT made improvements to the treatment of the multiplier, to Proposition 5.2, and to an example in \S~\ref{sec:rc-level12-example}. The results in this paper are the authors' own, and the authors take full responsibility for the content of the paper.

\section{Setup}\label{sec:setup}

\subsection{Notation}

The group $\Gamma(1)\coloneqq \SL_2(\Z)$ is generated by
\[
S\coloneqq \begin{pmatrix}
    0&-1 \\ 1&0
\end{pmatrix}
\quad \text{and} \quad 
T\coloneqq\begin{pmatrix}
    1&1 \\ 0&1
\end{pmatrix}.
\]
Let $\Gamma$ be a congruence subgroup of $\Gamma(1)$. 
We assume that $-I_2$ belongs to $\Gamma$ throughout this paper.

We set
\[
\GL_2^+(\R)\coloneqq \{ g\in\GL_2(\R) \mid \det(g)>0 \}, \quad \fH\coloneqq \{z\in\C  \mid \mathrm{Im}(z)>0 \}, \quad \bT\coloneqq\{z\in\C \mid |z|=1\}. 
\]
The element $g=\left( \begin{smallmatrix}
    a&b \\ c&d
\end{smallmatrix}\right)\in \GL_2^+(\R)$ acts on $\fH$ as
\begin{equation}\label{eq:Shimura1}
g\cdot z\coloneqq (az+b)(cz+d)^{-1} , \qquad z\in\fH\sqcup\R\sqcup\{\inf\}.      
\end{equation}
For $z\in\C$, we define $\sqrt{z}=z^{1/2}$ so that $-\pi/2<\arg(z^{1/2})\le\pi/2$. 
We set 
\[
j(g,z)\coloneqq cz+d, \quad \text{where $z\in\fH$ and $g=\begin{pmatrix}
    a&b \\ c&d 
\end{pmatrix} \in \GL_2^+(\R)$.}
\]
For $k\in\frac{1}{2}\Z$ and a function $f$ on $\fH$, we define
\[
f|_kg(z)\coloneqq \det(g)^{\frac{k}{2}}\ j(g,z)^{-k}f(g\cdot z), \quad g\in \GL_2^+(\R).
\]

\subsection{Modular forms with multipliers}\label{sec:modular-forms-multipliers}

Let $v$ denote a multiplier system of weight $k$ on $\Gamma$, that is,
$v$ is a mapping from $\Gamma$ to $\bT$ such that
\[
v(\gamma_1\gamma_2)j(\gamma_1\gamma_2,z)^k=v(\gamma_1)v(\gamma_2)j(\gamma_1,\gamma_2z)^kj(\gamma_2,z)^k
\]
holds for any $\gamma_1$, $\gamma_2\in\Gamma$ and any $z\in\fH$. 
Note that if $k$ is an integer, then $v$ is a homomorphism. If $k$ is half-integral, then $j(\gamma,z)^k$ does not satisfy the cocycle condition, and hence $v$ need not be a homomorphism. 

For each cusp $s=\rho_s\, i\inf$ $(\rho_s\in\Gamma(1))$, we set $\Gamma_s\coloneqq \{\gamma\in\Gamma \mid \gamma\, s=s\}$. 
Then, there exists an element $w_s\in\Z_{\geq 1}$ such that
\[
\rho_s^{-1} \Gamma_{s} \rho_s =\left\{ \pm \begin{pmatrix}
    1 & a w_s \\ 0 & 1  
\end{pmatrix}  \; \middle| \; a\in\Z \right\}=\langle -I_2,T^{w_s}\rangle. 
\]
There exists a unique element $\delta_s\in [0,1)$ such that
\[
v(\rho_s T^{w_s} \rho_s^{-1})=e^{2\pi i \delta_s}.
\]
In general, $\delta_s$ may be irrational.  If $v$ has finite order,
then $\delta_s\in\Q$.

Let $M_k(\Gamma,v)$ denote the space consisting of holomorphic functions $f$ such that
\begin{itemize}
    \item[(1)] $f|_k\gamma=v(\gamma)f$ holds for any $\gamma\in\Gamma$,
    \item[(2)] for each cusp $s$ we have the Fourier expansion
    \[
    f|_k\rho_s(z)=\sum_{\substack{n\in\delta_s+\Z\\ n\ge 0}} a_{f|_k\rho_s}(n) \, q^{n/w_s}, 
    \]
    where $q=e^{2\pi i z}$ and $\rho_s$, $w_s$ are given as above. 
\end{itemize}
If $M_k(\Gamma,v)\neq\{0\}$, choose a nonzero form
$f\in M_k(\Gamma,v)$.  Taking $\gamma=-I_2$ in (1) and using
$(-I_2)\cdot z=z$ gives
\[
 v(-I_2)\,j(-I_2,z)^k=1,
\]
and hence $v(-I_2)=(-i)^{2k}$.  If $M_k(\Gamma,v)=\{0\}$, this
argument is unavailable and no conclusion about $v(-I_2)$ follows.

Let $S_k(\Gamma,v)$ denote the space consisting of $f\in M_k(\Gamma,v)$ such that $a_{f|_k\rho_s}(0)=0$ for all cusps $s$.  
For $f\in M_k(\Gamma,v)$ and $g\in S_k(\Gamma,v)$, the normalized Petersson inner product is given by
\[
\langle f,g \rangle \coloneqq  \frac{1}{[\Gamma(1):\Gamma]} \int_{\Gamma\backslash \fH} f(z) \, \overline{g(z)} \, y^k \, \frac{dx\, dy}{y^2} ,
\]
where $z=x+iy\in\fH$.

\subsection{Shimura's multiplier}\label{sec:shimura-multiplier}

Following Shimura's paper \cite{Shi73}, we review the notation and basic facts.
Set
\[
\cG \coloneqq \left\{ (\alpha,\varphi(z))\; \middle| \;  
\alpha= \begin{pmatrix}
   a & b \\ c&d  
\end{pmatrix} \in\GL_2^+(\R), \;\; t\in\bT, \;\;
\begin{array}{c}   \text{$\varphi(z)$ is a hol. fun. on $\fH$ s.t.}  \\  \varphi(z)^2=t\, \det(\alpha)^{-1/2} (cz+d)   \end{array}
\right\} 
\]
A law of multiplication in $\cG$ is defined by
\[
(\alpha,\varphi(z))\, (\beta,\psi(z))=(\alpha\beta,\varphi(\beta\cdot z)\, \psi(z)).
\]

The identity element is $(I,1)$ and for any $(\alpha,\varphi(z)) \in \cG$, its inverse is given by $(\alpha^{-1},\varphi^{*}(z))$ where $\varphi^{*}(z) = \varphi^{-1}(\alpha^{-1}z)$. 

A subgroup $\cG_1$ of $\cG$ is defined by
\[
\cG_1\coloneqq \{ (\alpha,\varphi(z))\in \cG\mid \det(\alpha)=1\}.
\]
Define the action of $\xi=(\alpha,\varphi(z))\in\cG$ on $\fH\sqcup\R\sqcup\{\inf\}$ to be the same as \cref{eq:Shimura1} for $g=\alpha$.

For a positive integer $N$, we set
\[
\Gamma_0(N)\coloneqq\left\{ \begin{pmatrix}a&b \\ c&d \end{pmatrix}\in\SL_2(\Z) \;\middle|\; c\equiv 0 \pmod N \right\}.
\]
Define a multiplier system $v_0$ of weight $\frac{1}{2}$ on $\Gamma_0(4)$ as
\[
v_0(\gamma)\coloneqq \varepsilon_d^{-1}\cdot \left( \frac{c}{d}\right) , \qquad \gamma=\begin{pmatrix}
    a&b \\ c&d
\end{pmatrix}\in\Gamma_0(4)
\]
where
\[
\varepsilon_d\coloneqq \begin{cases}
    1 & \text{if $d\equiv 1 \pmod 4$} ,\\
    i & \text{if $d\equiv 3 \pmod 4$} ,
\end{cases}
\]
and $\left( \frac{c}{d}\right)$ means the quadratic residue symbol in the sense of \cite{Shi73}*{p.442--443}. 
Then, for $z\in\fH$ and $\theta(z)\coloneqq \sum_{n\in\Z} q^{n^2}$, we obtain
\[
v_0(\gamma)\ j(\gamma,z)^{\frac12}=\frac{\theta(\gamma\cdot z)}{\theta(z)} ,\qquad \gamma\in\Gamma_0(4).
\]
In addition, the mapping
\[
\Gamma_0(4)\ni \gamma \mapsto \gamma^*\coloneqq (\gamma,v_0(\gamma) j(\gamma,z)^{\frac{1}{2}})\in \cG_1
\]
defines an injective homomorphism. 
For every positive integer $N$ divisible by $4$, we write
\[
\Delta_0(N)\coloneqq\{\gamma^*\mid \gamma\in\Gamma_0(N)\}\subseteq\cG_1.
\]
Thus $\Gamma_0(N)\to\Delta_0(N)$, $\gamma\mapsto\gamma^*$, is an
isomorphism.  This notation will be used when computations in half-integral
weight are carried out inside $\cG$.
This means that $\gamma \mapsto v_0(\gamma)^\kappa$ becomes a multiplier system of weight $\frac{\kappa}{2}$ on $\Gamma_0(4)$, 
since $v_0$ becomes a multiplier system of weight $\frac{1}{2}$ by
\begin{align*}
  & (\gamma_1\gamma_2, v_0(\gamma_1)\,j(\gamma_1,\gamma_2 z)^{\frac12} \, v_0(\gamma_2)\,  j(\gamma_2,z)^{\frac12}) =  (\gamma_1, v_0(\gamma_1)\, j(\gamma_1,z)^{\frac12}) \ (\gamma_2, v_0(\gamma_2)\, j(\gamma_2,z)^{\frac12})\\
  &=\gamma_1^*\gamma_2^*=(\gamma_1\gamma_2)^* = (\gamma_1 \gamma_2, v_0(\gamma_1\gamma_2)\, j(\gamma_1\gamma_2,z)^{\frac12}).
\end{align*}
Take an integer $\kappa\in\Z$ and set $k\coloneqq \kappa/2$. 
When $k\notin\Z$, for a complex function $f$ on $\fH$ and $\xi\in \cG$, we define
\[
(f| [\xi]_k) (z)\coloneqq  \varphi(z)^{-\kappa} \, f(\xi\cdot z).
\]
For simplicity, we set $f| [\gamma]_k=f| [\gamma^*]_k$ for any $\gamma\in\Gamma_0(4)$, that is, 
\[
(f| [\gamma]_k) (z)= (v_0(\gamma)\ j(\gamma,z)^{\frac12})^{-\kappa} \, f(\gamma\cdot z).
\]
When $k$ is an integer, we define
\[
f| [g]_k \coloneqq f|_kg   , \qquad  g\in\GL_2^+(\R).
\]
If $k\notin\mathbb Z$, assume that $\Gamma\subseteq\Gamma_0(4)$ and set
\[
  M_k(\Gamma)
  :=
  M_k\bigl(\Gamma,v_0^\kappa|_\Gamma\bigr),
  \qquad
  S_k(\Gamma)
  :=
  S_k\bigl(\Gamma,v_0^\kappa|_\Gamma\bigr).
\]
If $k\in\mathbb Z$, set
\[
  M_k(\Gamma):=M_k(\Gamma,1),
  \qquad
  S_k(\Gamma):=S_k(\Gamma,1).
\]
Thus, in integral weight our convention of trivial Nebentypus means that
the multiplier is $v=1$.  Consequently,
$v(\rho_sT^{w_s}\rho_s^{-1})=1$ and hence $\delta_s=0$ for every cusp
$s$.  In half-integral weight, trivial Nebentypus means that the only
multiplier present is Shimura's standard multiplier $v_0^\kappa$; the
corresponding parameters $\delta_s$ need not vanish.

\section{Conjugated multiplier systems}\label{sec:conjugated-multipliers}

In this section, $M$ is an odd positive integer.  We record the two
conjugation calculations needed in Cases~2 and~3 of the proof of
Proposition~\ref{prop:generalizationProp2.3ofCKZ}.

For $\rho\in\SL_2(\Z)$, we set
\[
 \widetilde\rho\coloneqq (\rho,j(\rho,z)^{\frac12})\in\cG_1.
\]
If $\rho\in\Gamma_0(4)$, then $\rho^*=(I_2,v_0(\rho))\, \widetilde\rho$. 
When $\rho\in\SL_2(\Z)$ and $\Gamma'$ is a subgroup
such that $\rho^{-1}\Gamma'\rho\subseteq\Gamma_0(4)$, 
a function $v_\rho$ on $\Gamma'$ is defined by
\begin{equation}\label{eq:defvrho}
(\gamma, v_\rho(\gamma)j(\gamma,z)^{\frac12})  = \widetilde{\rho} \, (\rho^{-1}\gamma\rho)^* \, \widetilde{\rho}^{-1},
 \qquad \gamma\in\Gamma'.
\end{equation}
\begin{lemma}\label{lem:vrho} The function $v_\rho$ satisfies the following properties.
\begin{itemize}
    \item[(i)] The equality $v_\rho(\gamma)=v_0(\rho^{-1}\gamma\rho)\ \hat{v}_\rho(\gamma)$ holds, where
    \begin{equation}\label{eq:vrho}
  \hat{v}_\rho(\gamma)\coloneqq\frac{j(\rho,(\rho^{-1}\gamma\rho)\cdot z)^{\frac12}\ j(\rho^{-1}\gamma\rho, z)^{\frac12}}{j(\gamma,\rho\cdot z)^{\frac12}\ j(\rho, z)^{\frac12}} \quad \text{for any $z\in\fH$}.    
\end{equation}
\item[(ii)]  We have $\hat{v}_\rho(\gamma)=\pm 1$. 
\item[(iii)] $v_\rho$ is a multiplier system of weight $\frac{1}{2}$ on $\Gamma'$.
\end{itemize}
\end{lemma}
\begin{proof}
For $\gamma\in\Gamma'$, put $\eta=\rho^{-1}\gamma\rho\in\Gamma_0(4)$.
Since
\[
 \widetilde\rho^{-1}
 =\left(\rho^{-1},
 \frac{1}{j(\rho,\rho^{-1}\cdot z)^{1/2}}\right),
\]
direct multiplication in $\cG$ gives
\[
 \widetilde\rho\,\eta^*\,\widetilde\rho^{-1}
 =\bigl(\gamma,v_0(\eta)R(z)\bigr),
\]
where
\[
 R(z)\coloneqq
 \frac{
 j(\rho,\eta\rho^{-1}\cdot z)^{1/2}
 j(\eta,\rho^{-1}\cdot z)^{1/2}
 }{
 j(\rho,\rho^{-1}\cdot z)^{1/2}
 }.
\]
Using $j(AB,z)=j(A,B\cdot z)j(B,z)$ and
$\rho\eta=\gamma\rho$, we obtain
\begin{align*}
 R(z)^2
 =\frac{j(\rho\eta,\rho^{-1}\cdot z)}
          {j(\rho,\rho^{-1}\cdot z)}
 =\frac{j(\gamma\rho,\rho^{-1}\cdot z)}
          {j(\rho,\rho^{-1}\cdot z)}
 =j(\gamma,z).
\end{align*}
Since $\fH$ is connected and the continuous function
$R(z)/j(\gamma,z)^{1/2}$ takes values in $\{1,-1\}$,
this function is independent of $z$; denote its value by $\hat v_\rho(\gamma)$.
This explains (i) and (ii).

By \eqref{eq:defvrho} and the fact that the map $\eta\mapsto \eta^*$ is an injective homomorphism, we have
\begin{align*}
    & (\gamma\gamma',v_\rho(\gamma)j(\gamma,\gamma'z)^{\frac{1}{2}}v_\rho(\gamma')j(\gamma',z)^{\frac{1}{2}})=(\gamma,v_\rho(\gamma)j(\gamma,z)^{\frac{1}{2}})(\gamma',v_\rho(\gamma')j(\gamma',z)^{\frac{1}{2}}) \\
    &= \widetilde{\rho} \, (\rho^{-1}\gamma\rho)^* \, \widetilde{\rho}^{-1}\widetilde{\rho} \, (\rho^{-1}\gamma'\rho)^* \, \widetilde{\rho}^{-1}=\widetilde{\rho} \, (\rho^{-1}\gamma\gamma'\rho)^* \, \widetilde{\rho}^{-1}=(\gamma\gamma',v_\rho(\gamma\gamma')j(\gamma\gamma',z)^{\frac{1}{2}}).
\end{align*}
Hence, we obtain the assertion (iii). 
\end{proof}

Let
\[
 \beta\coloneqq\mat{1}{0}{2M}{1}\in\SL_2(\Z).
\]
The matrix $\beta$ normalizes $\Gamma_0(4M)$, because
\[
 \beta^{-1}\mat{a}{b}{c}{d}\beta
 =\mat{a+2Mb}{b}{c+2M(-a+d)-4M^2b}{d-2Mb}.
\]
Taking $\rho=\beta$ and $\Gamma'=\Gamma_0(4M)$ gives the function
$v_\beta$ used in the following lemma.

\begin{lemma}\label{lem:beta-multiplier}
For every $\kappa\in\Z$, the map $v_\beta^\kappa$ is a multiplier system
of weight $\kappa/2$ on $\Gamma_0(4M)$.  Moreover,
\[
 v_\beta(T)=i.
\]
If $\kappa$ is odd and
$h\in M_{\kappa/2}(\Gamma_0(4M))$, then the transform by $\beta^{-1}$ has
multiplier $v_\beta^\kappa$:
\[
 h\big|_{\kappa/2}\beta^{-1}
 \in M_{\kappa/2}\bigl(\Gamma_0(4M),v_\beta^\kappa\bigr).
\]
If $h$ is cuspidal, then so is this transform.
\end{lemma}

\begin{proof}
The first assertion follows immediately from the fact that $v_\beta$ is a multiplier system of weight $\frac{1}{2}$.
For the value at $T$, one has
\[
 \beta^{-1}T\beta
 =\mat{1+2M}{1}{-4M^2}{1-2M}.
\]
Hence, 
\[
-\frac{\pi}{2}<\arg(j(\beta^{-1}T\beta, i)^{\frac12})<0.
\]
By \eqref{eq:vrho}, this inequality, $\arg(j(T,\beta\cdot i)^{\frac12})=0$, and $0<\arg(j(\beta,z)^{\frac12})<\frac{\pi}{2}$ $(z\in\fH)$, we obtain
\[
-\pi< \arg(\hat{v}_\beta(T))<\frac{\pi}{2}.
\]
This implies $\hat{v}_\beta(T)=1$ by Lemma \ref{lem:vrho} (ii). 
For $\beta^{-1}T\beta$, both $c=-4M^2$ and $d=1-2M$ are negative.
Shimura's quadratic symbol includes the sign of a negative denominator
(see \cite{Shi73}*{p.~442});
in particular, $\kro{c}{-1}=-1$ when $c<0$.  Since $M$ is odd,
$2M-1\equiv1\pmod4$, and hence
\[
 \kro{-4M^2}{1-2M}
 =-\kro{-4M^2}{2M-1}
 =(-1)(1)=-1.
\]
Also $1-2M\equiv3\pmod4$. 
Therefore, together with \eqref{eq:vrho} and $\hat{v}_\beta(T)=1$, we obtain
\[
 v_\beta(T)
 =\varepsilon_{1-2M}^{-1}\kro{-4M^2}{1-2M}
 =i^{-1}(-1)=i.
\]
The final assertion is the transformation law obtained from the same
conjugated slash action.

Here is the detail behind the last assertion, distinguishing the
ordinary slash operator from the action of a lift in $\cG$.
The notation $h\big|_{\kappa/2}\beta^{-1}$ in the statement denotes the
ordinary slash operator defined in Section~\ref{sec:setup}; explicitly,
\[
 \bigl(h\big|_{\kappa/2}\beta^{-1}\bigr)(z)
 =(1-2Mz)^{-\kappa/2}h(\beta^{-1}\cdot z).
\]
For $\widetilde\beta=(\beta,(2Mz+1)^{1/2})\in\cG_1$, since
$j(\beta,\beta^{-1}\cdot z)=\frac{1}{1-2Mz}$,
and $1-2Mz$ lies in the lower half-plane, our square-root convention gives
\[
 \widetilde\beta^{-1}
 =\left(\beta^{-1},\frac{1}{j(\beta,\beta^{-1}\cdot z)^{1/2}}\right)
 =\bigl(\beta^{-1},(1-2Mz)^{1/2}\bigr).
\]
Thus, for this particular $\beta$, the ordinary slash agrees exactly with
the action of the inverse lift:
\[
 g\coloneqq h\big|_{\kappa/2}\beta^{-1}
 =h|[\widetilde\beta^{-1}]_{\kappa/2}.
\]
By the definition of
$M_{\kappa/2}(\Gamma_0(4M),v_\beta^\kappa)$, the transformation law to
prove is
\[
 g\big|_{\kappa/2}\gamma=v_\beta(\gamma)^\kappa g,
 \qquad \gamma\in\Gamma_0(4M),
\]
where $(g|_{\kappa/2}\gamma)(z)=j(\gamma,z)^{-\kappa/2}g(\gamma\cdot z)$, i.e. we want to check that 
\[g(\gamma\cdot z)(j(\gamma,z)^{1/2}v_\beta(\gamma))^{-\kappa}=g(z)\] i.e.,  
\[ g|[L_\gamma]_{\kappa/2}(z)= g(z) \text{ where } L_\gamma:=\bigl(\gamma,v_\beta(\gamma)j(\gamma,z)^{1/2}\bigr).\]

For $\gamma\in\Gamma_0(4M)$, set
$\eta=\beta^{-1}\gamma\beta\in\Gamma_0(4M)$.  By \eqref{eq:defvrho},
\[
 L_\gamma=
 \bigl(\gamma,v_\beta(\gamma)j(\gamma,z)^{1/2}\bigr)
 =\widetilde\beta\eta^*\widetilde\beta^{-1}.
\]
Using the action of $\cG$ and $h|[\eta^*]_{\kappa/2}=h$, we obtain
\begin{align*}
 g|[L_\gamma]_{\kappa/2}
 &=h|[\widetilde\beta^{-1}L_\gamma]_{\kappa/2}
 =h|[\eta^*\widetilde\beta^{-1}]_{\kappa/2}\\
 &=h|[\widetilde\beta^{-1}]_{\kappa/2}=g.
\end{align*}

Finally, since $\beta$
normalizes $\Gamma_0(4M)$, the change of variables $\beta^{-1}$ permutes
its cusp classes.  Holomorphy at every cusp is therefore preserved, as is
vanishing at every cusp when $h$ is cuspidal.
\end{proof}

Next, define
\[
 \Gamma_0^0(4M)\coloneqq
 \left\{\mat{a}{b}{c}{d}\in\Gamma_0(4M)\ \middle|\ b\equiv0\pmod4\right\},
 \qquad
 \omega\coloneqq\mat{1}{0}{M}{1},
\]
and we have $\widetilde{\omega}=\bigl(\omega,(Mz+1)^{1/2}\bigr)\in\cG_1$. 
For $\alpha=\mat{a}{b}{c}{d}\in\Gamma_0^0(4M)$, 
$\omega^{-1}\alpha\omega$ belongs to $\Gamma_0(4M)$: indeed,
\[
 \omega^{-1}\mat{a}{b}{c}{d}\omega
 =\mat{a+Mb}{b}{c+M(-a+d)-M^2b}{d-Mb},
\]
and $d-a\equiv0\pmod4$ follows from $ad\equiv1\pmod{16}$.
Thus the preceding general construction applies with $\rho=\omega$ and
$\Gamma'=\Gamma_0^0(4M)$; we denote the resulting multiplier by
$v_\omega$.

\begin{lemma}\label{lem:omega-multiplier} 
For every $\alpha\in\Gamma_0^0(4M)$, 
\begin{equation}\label{eq:omega-conjugation}
\tilde{\omega}(\omega^{-1}\alpha\omega)^*\tilde{\omega}^{-1} = \alpha^*.
\end{equation}
In particular, $v_\omega=v_0$ on $\Gamma_0^0(4M)$, so
$v_\omega^\kappa$ is a multiplier system of weight $\kappa/2$ on this
group for every $\kappa\in\Z$.

If $h\in M_{\kappa/2}(\Gamma_0(4M))$ with $\kappa$ odd, then
\[
 h|[\widetilde{\omega}^{-1}]_{\kappa/2}
 \in M_{\kappa/2}(\Gamma_0^0(4M)).
\]
If $h$ is cuspidal, then so is this transform.
Its multiplier on $T^4$ has value $1$; equivalently, its cusp parameter at
infinity, whose width for $\Gamma_0^0(4M)$ is $4$, is $\delta=0$.
\end{lemma}

\begin{proof}
    
Write $\alpha=\mat{a}{b}{c}{d}\in\Gamma_0^0(4M)$ and
\[
 \eta\coloneqq\omega^{-1}\alpha\omega
 =\mat{a+Mb}{b}{c'}{d'},
 \qquad
 c'=c-Ma-M^2b+Md,
 \qquad d'=d-Mb.
\]
Since $b\equiv0\pmod4$, we have $\eta\in\Gamma_0(4M)$, and
$d'\equiv d\pmod{4M}$; in particular,
$\varepsilon_{d'}=\varepsilon_d$.

We first prove the conjugation identity under the additional
assumptions $d>0$ and $d'>0$. We have 
\[
 \widetilde{\omega}^{-1}
 =\bigl(\omega^{-1},(1-Mz)^{1/2}\bigr).
\]
Put $w=\omega\cdot z$ and
\[
 P(z)\coloneqq
 (1-M(\alpha\cdot w))^{1/2}
 (cw+d)^{1/2}(Mz+1)^{1/2}.
\]
By the group law, the second component of
$\widetilde{\omega}^{-1}\alpha^*\widetilde{\omega}$ is
\[
 \varepsilon_d^{-1}\kro{c}{d}P(z).
\]
Direct calculation gives
\[
 P(z)^2
 =\bigl((c-Ma)w+d-Mb\bigr)(Mz+1)
 =c'z+d'.
\]
Thus $P(z)/(c'z+d')^{1/2}$ is a continuous function on
$\fH$ taking values in $\{1,-1\}$, and hence is constant.
As $z=iy$ tends to $0$ with $y>0$, the three radicands
defining $P(z)$ tend respectively to
$d'/d$, $d$, and $1$, all of which are positive. Therefore
\[
 \lim_{y\to0^+}
 \frac{P(iy)}{(c'iy+d')^{1/2}}
 =
 \frac{(d'/d)^{1/2}d^{1/2}}{(d')^{1/2}}
 =1.
\]
Consequently,
\[
 P(z)=(c'z+d')^{1/2}.
\]

We next compare the quadratic symbols.
The determinant relation $ad-bc=1$ implies
\[
 c'd\equiv-M\pmod{d'},
 \qquad
 (-b)c\equiv1\pmod d.
\]
Moreover, $\gcd(d,d')=1$ and $\gcd(M,dd')=1$.
Since $d,d'>0$ and $d'\equiv d\pmod{4M}$,
quadratic reciprocity gives
\begin{align*}
 \kro{c'}{d'}
=\kro{-M}{d'}\kro{d}{d'}
=\kro{M}{d'}\kro{d'}{d}
=\kro{M}{d}\kro{-bM}{d}
=\kro{-b}{d}
 =\kro{c}{d}.
\end{align*}
Together with $\varepsilon_{d'}=\varepsilon_d$, this proves
\[
 \widetilde{\omega}^{-1}\alpha^*\widetilde{\omega}
 =\eta^*
 \qquad\text{when }d>0\text{ and }d'>0.
\]

We now remove these positivity assumptions.
Both assignments
\[
 \alpha\longmapsto
 \widetilde{\omega}^{-1}\alpha^*\widetilde{\omega},
 \qquad
 \alpha\longmapsto(\omega^{-1}\alpha\omega)^*
\]
are group homomorphisms on $\Gamma_0^0(4M)$.
For $\alpha=T^{-4}$, one has $d=1$ and $d'=1+4M$,
so the identity just proved applies. It therefore holds
for every $T^{4j}$, $j\in\Z$.
It also holds for $-I_2$, since
$(-I_2)^*=(-I_2,1)$ is central in $\cG$.

For an arbitrary $\alpha$, replacing it by $-\alpha$ if
necessary allows us to suppose that $d>0$.
Left multiplication by $T^{4j}$ leaves $d$ unchanged and
replaces $b$ by $b+4jd$. Hence the corresponding value of
$d'$ becomes
\[
 d-M(b+4jd)=d'-4jMd,
\]
which is positive for all sufficiently negative integers $j$. 
The conjugation identity therefore holds for $T^{4j}\alpha$
for all sufficiently negative integers $j$.
Since it also holds for $T^{4j}$, the homomorphism property
and cancellation prove it for $\alpha$.
This establishes \eqref{eq:omega-conjugation} in full generality.

By the definition of $v_\omega$, this identity implies
$v_\omega=v_0$ on $\Gamma_0^0(4M)$, and hence gives the
assertion about $v_\omega^\kappa$.

Finally, for $\alpha\in\Gamma_0^0(4M)$,
\begin{align*}
 \bigl(h|[\widetilde{\omega}^{-1}]_{\kappa/2}\bigr)|[\alpha^*]_{\kappa/2}
 &=h|[\widetilde{\omega}^{-1}\alpha^*\widetilde{\omega}]_{\kappa/2}
       |[\widetilde{\omega}^{-1}]_{\kappa/2}\\
 &=h|[\eta^*]_{\kappa/2}|[\widetilde{\omega}^{-1}]_{\kappa/2}
  =h|[\widetilde{\omega}^{-1}]_{\kappa/2}.
\end{align*}
Here we used $\eta\in\Gamma_0(4M)$ and the modularity of $h$.
Since $\omega^{-1}\in\SL_2(\Z)$ maps rational cusps to
rational cusps, 
the holomorphy at every cusp is
preserved, as is vanishing at every cusp when $h$ is cuspidal.

Finally, $v_0(T^4)=1$. Since the cusp width at infinity
for $\Gamma_0^0(4M)$ is $4$, its cusp parameter is $\delta=0$.
Taking $\alpha=T^4$ gives the final assertion.
\end{proof}

\section{Rankin-Cohen bracket and first Shimura map}\label{sec:bracket-shimura}


For a $C^\inf$ function $g$ on $\fH$, we set
\[
g^{(j)}(z)\coloneqq  \frac{\partial^j g}{\partial z^j}(z). 
\]
Assume that $f_1$ and $f_2$ are $C^\inf$ functions on $\fH$. 
For $k_1$, $k_2\in \frac{1}{2}\Z_{>0}$ and $\nu \in \Z_{\ge 0}$, 
\[
[f_1,f_2]_\nu\coloneqq (2\pi i)^{-\nu} \sum_{j=0}^\nu (-1)^{\nu-j}\begin{pmatrix}
    \nu \\ j
\end{pmatrix}
\frac{\Gamma(k_1+\nu) \, \Gamma(k_2+\nu)}{\Gamma(k_1+j) \, \Gamma(k_2+\nu-j)}\, f_1^{(j)}\, f_2^{(\nu-j)}.
\]
This is called the Rankin--Cohen bracket. 
We use the fact that, for $\gamma\in\SL_2(\R)$, the Rankin--Cohen bracket satisfies the covariance identity
    \begin{equation}\label{eq:covariance}
    [f_1|_{k_1}\gamma,f_2|_{k_2}\gamma]_\nu = [f_1,f_2]_\nu|_{k_1+k_2+2\nu}\gamma ,
    \end{equation}
    see \cite{Coh75}*{Theorem 7.1 a)}.
\begin{theorem}\label{thm:Cohen}
    Assume that $f_1\in M_{k_1}(\Gamma,v_1)$ and $f_2\in M_{k_2}(\Gamma,v_2)$. 
    Then, we have $[f_1,f_2]_\nu\in M_{k_1+k_2+2\nu}(\Gamma,v_1v_2)$. 
    Moreover, if $\nu>0$ or at least one of $f_1$ and $f_2$
    is cuspidal, then $[f_1,f_2]_\nu$ is cuspidal.
\end{theorem}
\begin{proof}
    The first assertion follows from \eqref{eq:covariance}. See also \cite{CKZ24}*{p.5026}. (The description in Cohen's paper seems to be somewhat confusing, compare \cite{Coh75}*{Corollary 7.2} with \cite{CKZ24}*{p.5026}.) 
    The assertion concerning cuspidality follows by considering
    the Fourier expansions at each cusp, since the Rankin--Cohen
    bracket commutes with the slash action and differentiation
    annihilates the constant term.
\end{proof}

For an integer $R\in\Z_{>0}$, define a Dirichlet character $\mathbf{1}_R$ modulo $R$ by
\[
\mathbf{1}_R(m)\coloneqq \begin{cases}
    1 & \text{if $(m,R)=1$}, \\
    0 & \text{otherwise.}
\end{cases}
\]
Let $k$ be a nonnegative integer and $M$ an odd positive integer. Set $N=4M$.
The Kohnen plus space $S^+_{k+\frac12}(\Gamma_0(N))$ consists of the forms
\[
 g(z)=\sum_{n=1}^{\infty}c(n)q^n\in S_{k+\frac12}(\Gamma_0(N))
\]
such that $c(n)=0$ whenever $(-1)^kn\equiv2,3\pmod4$.

For the definition of the first Shimura map, we further assume that $k$ is positive and even. For $g\in S^+_{k+\frac{1}{2}}(\Gamma_0(N))$,
we define a function $\cS_1(g)$ on $\fH$ by
\[
\cS_1 (g)(z)\coloneqq \sum_{n=1}^\inf \left(\sum_{d\mid n} \mathbf{1}_M(d)\, d^{k-1}\, c\left( \frac{n^2}{d^2} \right) \right)\, q^n .
\]
Then, $\cS_1 (g) \in S_{2k}(\Gamma_0(M))$, see \cite{Koh85}*{Theorem 2}. 
This map 
\[
\cS_1\colon S^+_{k+\frac{1}{2}}(\Gamma_0(N))\to S_{2k}(\Gamma_0(M))
\]
is called the first Shimura map. 
Note that the definition of $\cS_1$ depends on $M$.
When we wish to indicate the level explicitly, we write
$\cS_1^{(4M)}$ for $\cS_1$.
If $k$ is not even or if $M$ is not odd, the definitions and results become somewhat more complicated, see \cite{Shi73}*{\S3}. 
\begin{proposition}\label{prop:shimura-bracket}
Take integers $k$, $M \in\Z_{>0}$.
Suppose that $k$ is even and $M$ is odd, and let $\nu\in\Z_{\geq0}$.
Set $N=4M$.  
Take a normalized Hecke eigen newform $f\in S_k^\new(\Gamma_0(M))$. 
Define a cusp form $\tilde{f}\in S_k(\Gamma_0(N))$ as
\[
\tilde{f}(z)\coloneqq 2^{-k}f|[\left(\begin{smallmatrix}
    4&0 \\ 0&1
\end{smallmatrix}\right)]_k(z)=f(4z). 
\]
Then, we obtain
\[
\frac{(k+2\nu-1)!}{(k+\nu-1)!} \, \cS_1([\theta,\tilde{f}]_\nu)=[f,f]_{2\nu}\in S_{2k+4\nu}(\Gamma_0(M)). 
\]
\end{proposition}
\begin{proof}
Write
\[
f(z)=\sum_{n=1}^{\infty}a(n)q^n,
\qquad
\widetilde f(z)=f(4z)=\sum_{n=1}^{\infty}a(n)q^{4n}.
\]
By Theorem~\ref{thm:Cohen}, and since $\widetilde f$ is cuspidal,
\[
[\theta,\widetilde f]_\nu
\in S_{k+\frac12+2\nu}(\Gamma_0(4M)).
\]
Differentiation does not change Fourier exponents, so every exponent occurring in
$[\theta,\widetilde f]_\nu$ is of the form $r^2+4n\equiv 0,1\pmod 4$, $r\in\Z,\ n\geq1$. 
Since $k+2\nu$ is even, this is precisely the Kohnen plus-space condition. Hence the bracket $[\theta,\widetilde f]_\nu \in S^+_{k+\frac12+2\nu}(\Gamma_0(4M))$.

Since $f$ is a newform we have the Hecke relation
\[
a(m)a(n)
=
\sum_{d\mid(m,n)}
\mathbf{1}_M(d)d^{k-1}
a\left(\frac{mn}{d^2}\right),
\]
see \cite{Miy89}*{\S4.5}.  Substituting this relation into the Fourier-coefficient formula defining
the Shimura map $\mathcal{S}_1$ and repeating the calculation in
\cite{CKZ24}*{Proposition~2.1} yields the stated identity. 
\end{proof}

\section{Poincar\'e series}\label{sec:poincare}

Fix a weight $k\in\frac{1}{2}\Z$. Let $v$ be a multiplier system of weight $k$ on $\Gamma$.
There exists an element $w\in\Z_{\ge 1}$ such that 
\[
\Gamma_\inf =\left\{ \pm \begin{pmatrix}
    1 & a w \\ 0 & 1  
\end{pmatrix}  \; \middle| \; a\in\Z \right\}\subset \Gamma. 
\]
Then, there exists $\delta\in [0,1)$ such that
\[
v(T^w)=e^{2\pi i \delta}.
\]
For each $m\in\Z_{\ge 0}+\delta$, we set
\[
P_{k,m,v}^{\Gamma}(z)\coloneqq \sum_{\gamma\in \Gamma_\inf\bs \Gamma}  v(\gamma)^{-1}(cz+d)^{-k}e^{2\pi i m(\gamma\cdot z)/w}, \qquad \gamma=\begin{pmatrix}
    a&b \\ c&d
\end{pmatrix}.  
\]
Assume that $v(-I_2)=(-i)^{2k}$.
Since $v(T^w)=e^{2\pi i\delta}$ and $m\in\mathbb Z+\delta$,
the summand is invariant under left multiplication of $\gamma$
by $T^w$ and $-I_2$, hence by every element of $\Gamma_\infty$.
Although this definition appears to differ from that of \cite{CKZ24} by a factor of $1/2$, our definition of $\Gamma_\inf$ is different from theirs, and hence our $P_{k,m,v}^{\Gamma}$ coincides with theirs.


\begin{proposition}\label{prop:poincare}
Assume $k>2$.  
\begin{itemize}
    \item The series $P_{k,m,v}^{\Gamma}(z)$ converges absolutely and uniformly on compact subsets of $\fH$. 
    In addition, $P_{k,m,v}^{\Gamma}\in M_k(\Gamma,v)$. 
    \item When $m=0$, $P_{k,m,v}^{\Gamma}\notin S_k(\Gamma,v)$.
    \item When $m>0$, $P_{k,m,v}^{\Gamma}\in S_k(\Gamma,v)$. 
    \item For $h(z)=\sum_{n\in\Z+\delta,\; n\ge0} c(n)\, q^{n/w} \in S_k(\Gamma,v)$ and $m>0$, we have
    \[
    \langle h,P_{k,m,v}^{\Gamma}\rangle=\frac{1}{[\SL_2(\Z):\Gamma]} \frac{\Gamma(k-1)\, w^k}{(4\pi m)^{k-1}} \, c(m).
    \]
\end{itemize}
\end{proposition}    
\begin{proof}
See \cite{Miy89}*{\S2.6} for $k\in\Z$ and \cite{Zun18}*{\S8} for $k\notin\Z$.     
\end{proof}

The following proposition is given in \cite{CKZ24}*{Proposition 2.2} as a generalization of Zagier's formula. 
Proposition \ref{prop:poincare} is used in its proof. 
\begin{proposition}\label{prop:CKZ2.2}
Let $\nu\in\Z_{\ge 0}$, $k_1\in\frac{1}{2}\Z_{>0}$, $k_2\in\frac12\Z$, $k_2>k_1+2$. 
Let $v_1$ and $v_2$ be multiplier systems for $\Gamma$ of weights $k_1$ and $k_2$, respectively. We set $v=v_1v_2$. 
Suppose
\begin{align*}
   & g(z)=\sum_{\substack{n\in\Z+\delta_1\\ n\ge0}} b(n)\, q^{n/w}\in M_{k_1}(\Gamma,v_1), \\
   & f(z)=\sum_{\substack{n\in\Z+\delta_1+\delta_2 \\ n>0}} a(n) \, q^{n/w} \in S_{k_1+k_2+2\nu}(\Gamma,v),
\end{align*}
and $e^{2\pi i\delta_j}= v_j(T^w)$ with $\delta_j\in [0,1)$.
Assume $v_2(-I_2)=(-i)^{2k_2}$.
For any $m\in\Z+\delta_2$, $m> 0$, we obtain
\begin{align*}
    \langle f,[g,P^\Gamma_{k_2,m,v_2}]_\nu \rangle=& \frac{w^{k_1+k_2+\nu}}{[\SL_2(\Z):\Gamma]}\frac{\Gamma(k_1+k_2+2\nu-1)}{(4\pi)^{k_1+k_2+2\nu-1}} \sum_{\mu=0}^\nu (-m)^\mu \begin{pmatrix}
        \nu \\ \mu
    \end{pmatrix} \frac{\Gamma(k_1+\nu) \, \Gamma(k_2+\nu)}{\Gamma(k_1+\nu-\mu)\, \Gamma(k_2+\mu)} \\
    & \sum_{\substack{n\in\Z+\delta_1 \\ n\ge0}} n^{\nu-\mu}\frac{a(m+n)\, \overline{b(n)}}{(m+n)^{k_1+k_2+2\nu-1}}.
\end{align*}
\end{proposition}
\begin{remark}
To ensure convergence, in this proposition we replace the hypothesis $k_2>2$ in \cite{CKZ24}*{Proposition 2.2} with the stronger hypothesis $k_2>k_1+2$.

For example, take $\Gamma=\SL_2(\Z)$, $k_1=8$, and $k_2=4$, with $g$ an Eisenstein series and $f$ the Ramanujan delta function. 
The sequence $u_r=2^{-4r}\tau(2^r)$ satisfies $\max\{|u_{r+1}|,|u_{r+2}|\}\ge\frac{16}{5}|u_r|$ by using the Hecke relation, where $\tau$ is the Ramanujan tau function.
Since $|\tau(n+1)|\, \sigma_7(n)/ (n+1)^{11} \ge (1-2^{-r})^7 |u_r|$ $(n=2^r-1)$, 
the inequality implies that the terms of the series on the right-hand side fail to tend to $0$ as $n\to\inf$. 
Thus, the series on the right-hand side of \cite{CKZ24}*{Proposition 2.2} need not converge in the ordinary sense, although the identity may still hold under a suitable interpretation of the series. 
\end{remark}
\begin{proof}
Fix an element $z\in \fH$. 
Choose $\gamma\in\Gamma(1)$ such that $\gamma z$ is in the standard fundamental
domain of $\Gamma(1)$ on $\fH$. 
By the Fourier expansions and Cauchy's inequalities on $|\zeta-z|\leq y/2$, for some $\eta>0$,
\begin{equation}\label{eq:prop522}
  y^{\frac{k_1+k_2+2\nu}{2}}|f(z)|\ll e^{-\eta \mathrm{Im}(\gamma z)},\qquad
  y^{\frac{k_1}{2}+j}|g^{(j)}(z)|\ll \mathrm{Im}(\gamma z)^{\frac{k_1}{2}} \quad (0\leq j\leq\nu).    
\end{equation}
Write $\|F\|_y\coloneqq \sup_x|F(x+iy)|$. 
If $0<y\leq1$, then $\mathrm{Im}(\gamma z)\leq1/y$. 
Hence, for $0<y\leq1$, by \eqref{eq:prop522},
\begin{equation}\label{eq:prop523}
  y^{k_1+k_2+2\nu-2}\|f\|_y \, \|q^{m/w}g^{(\nu-\mu)}\|_y\ll y^{\frac{k_2-k_1}{2}+\mu-2}.    
\end{equation}
Since $k_2>k_1+2$, the exponent exceeds $-1$. 

By the absolute convergence of $P^\Gamma_{k_2,m,v_2}$ (see Proposition \ref{prop:poincare}) and the covariance \eqref{eq:covariance}, we obtain
\begin{equation}\label{eq:prop521}
  [g,P^\Gamma_{k_2,m,v_2}]_\nu
  =
  \sum_{\gamma\in\Gamma_\infty\backslash\Gamma}
  v(\gamma)^{-1}
  \bigl([g,q^{m/w}]_\nu|_{k_1+k_2+2\nu}\gamma\bigr).    
\end{equation}
By \eqref{eq:prop523} we obtain 
\[
\int_0^\infty\int_0^w
|f(z)\, [g,q^{m/w}]_\nu(z)|\, y^{k_1+k_2+2\nu-2}\,dx\,dy<\infty.
\]
Hence, by \eqref{eq:prop521} and this absolute convergence,
\begin{equation}\label{eq:prop524}
  \bigl\langle f,[g,P^\Gamma_{k_2,m,v_2}]_\nu\bigr\rangle
  =
  \frac{1}{[\Gamma(1):\Gamma]}
  \int_0^\infty\int_0^w
  f(z)\, \overline{[g,q^{m/w}]_\nu(z)}
  \, y^{k_1+k_2+2\nu-2}\,dx\,dy.    
\end{equation}

Recall that $f(z)=\sum_{n} a(n) \, q^{n/w}$ and $q^{m/w}g^{(\nu-\mu)}= (2\pi i)^{\nu-\mu} w^{-\nu+\mu}\sum_n n^{\nu-\mu}b(n)q^{(m+n)/w}$.  By using Parseval's identity on $[0,w]$ and the Cauchy--Schwarz inequality, one can prove
\begin{equation}\label{eq:prop525}
  \sum_n n^{\nu-\mu}|a(m+n)b(n)|e^{-4\pi(m+n)y/w}
  \ll \|f\|_y\|q^{m/w}g^{(\nu-\mu)}\|_y,    
\end{equation}
where $n\in\mathbb Z+\delta_1$, $n\geq0$, and $0^0=1$.
Since 
\[
\int_0^\infty e^{-4\pi(m+n)y/w}y^{k_1+k_2+2\nu-2}\,dy=\frac{w^{k_1+k_2+2\nu-1}\Gamma(k_1+k_2+2\nu-1)}{(4\pi)^{k_1+k_2+2\nu-1}(m+n)^{k_1+k_2+2\nu-1}},
\]
by using the Fubini--Tonelli theorem, \eqref{eq:prop523}, \eqref{eq:prop524} and \eqref{eq:prop525}, we obtain the assertion and the absolute convergence of the series
\[
\sum_{\substack{n\in\Z+\delta_1 \\ n\ge0}} n^{\nu-\mu}\frac{a(m+n)\, \overline{b(n)}}{(m+n)^{k_1+k_2+2\nu-1}}. \qedhere
\]
\end{proof}

\section{Generalization of results of Choie--Kohnen--Zhang to level
\texorpdfstring{$4M$}{4M}}\label{sec:main-results}

Let $M$ be a positive integer and set $N=4M$.
We retain the notation of Sections~\ref{sec:setup}--%
\ref{sec:bracket-shimura}.

Shimura defined the involution (\cite{Shi73}, Proposition~1.4)
\[
 W_4f\coloneqq
 f\big|\bigl[\bigl(\mat{0}{-1}{4}{0},(-2iz)^{1/2}\bigr)\bigr]_{k+\frac12}
\]
on $M_{k+\frac12}(\Gamma_0(4))$, and the operator
(\cite{Shi73}, Theorem~1.7)
\[
 (U_4f)(z)\coloneqq
 2^{\frac{2k-3}{2}}\sum_{s=0}^3
 f\big|\bigl[\bigl(\mat{1}{s}{0}{4},2^{1/2}\bigr)\bigr]_{k+\frac12}(z)
 =\frac14\sum_{s=0}^3 f\left(\frac{z+s}{4}\right)
\]
on $M_{k+\frac12}(\Gamma_0(N))$ whenever $4\mid N$.

For odd $M$, the self-adjoint involution $\widetilde W_4$ of
\cite{BP20}*{Propositions 4.9 and 4.10} on
$S_{k+\frac12}(\Gamma_0(4M))$ is defined as follows.
Choose $n,m_0\in\Z$ satisfying $4n-m_0M=1$ and put
\[
 W'_4\coloneqq\mat{4n}{m_0}{4M}{4},
 \qquad
 \mathcal W_4\coloneqq\bigl(W'_4,(2Mz+2)^{1/2}\bigr)\in\cG.
\]
Then
\[
 (\widetilde W_4 f)(z)\coloneqq
 \frac{1+i^{2k+1}}{\sqrt2}\kro{-1}{M}^{k+3/2}
 f\big|[\mathcal W_4]_{k+\frac12}(z).
\]
On noncuspidal forms we define $\widetilde W_4$ by the same normalized
slash expression. We use self-adjointness and the identity
$\widetilde W_4^2 f=f$ only for cusp forms.

Recall that $S^+_{k+\frac12}(\Gamma_0(4M))$ denotes the Kohnen plus space
defined in Section~\ref{sec:bracket-shimura}.  Equivalently,
\[
 f\in S^+_{k+\frac12}(\Gamma_0(4M))
 \iff \widetilde W_4U_4f=2^kf
 \iff \widetilde W_4f=2^{-k}U_4f.
\]

When $M=1$, Kohnen plus space condition is given in terms of $W_4$ as follows: 
\[f\in S_{k+\frac12}^{+}(\Gamma_0(4)) \iff W_4U_4f = \kro{2}{2k+1}2^k f. \]

\begin{lemma}\label{lem:4M1}
Let $M$ be an odd positive integer, and let $k_1,k,\nu$ be nonnegative
integers with $k_1$ even, $k_1>0$.
Let $g\in M_{k_1}(\Gamma_0(4M))$ and $h\in M_{k+\frac12}(\Gamma_0(4M))$. Then
\[
 [g|_{k_1}W'_4,\widetilde W_4 h]_\nu =
 \widetilde W_4([g,h]_\nu).
\]
\end{lemma}
\begin{proof}
The proof follows the same idea as that of Lemma 3.1 in \cite{CKZ24}. 

Put $\alpha=\frac12 W'_4=\mat{2n}{m_0/2}{2M}{2}\in\SL_2(\R)$.
Then $g|_{k_1}W'_4=g|_{k_1}\alpha$.
For $(\alpha,\varphi_\alpha)\coloneqq(\alpha,(2Mz+2)^{1/2})\in\cG$, we have
\[
 \widetilde W_4 h=\frac{1+i^{2k+1}}{\sqrt{2}}\kro{-1}{M}^{k+3/2}
 h|[(\alpha,\varphi_\alpha)]_{k+\frac12}.
\]
Put $r=k_1+k+2\nu$. Since $k_1$ is even, $r\equiv k\pmod2$.
The Rankin--Cohen bracket commutes with the slash action of $\alpha$
(cf. \cite{Coh75}*{Theorem 7.1 a)}). Thus,
\begin{align*}
 [g|_{k_1}W'_4,\widetilde W_4 h]_\nu
 &=\left[g|_{k_1}\alpha,\frac{1+i^{2k+1}}{\sqrt{2}}\kro{-1}{M}^{k+3/2}
 h|[(\alpha,\varphi_\alpha)]_{k+\frac12}\right]_\nu\\
 &=\frac{1+i^{2k+1}}{\sqrt{2}}\kro{-1}{M}^{k+3/2}
 [g,h]_\nu\big|[(\alpha,\varphi_\alpha)]_{r+\frac12}\\
 &=\kro{-1}{M}^{-k_1-2\nu}\widetilde W_4([g,h]_\nu)
 =\widetilde W_4([g,h]_\nu),
\end{align*}
where the second last equality follows since $\frac{1+i^{2k+1}}{\sqrt{2}} \left( \frac{1+i^{2r+1}}{\sqrt{2}} \right)^{-1} = 1$ and the last since $k_1+2\nu$ is even. 

\end{proof}

\begin{lemma}\label{lem:plus-space-inner-product}
Let $M$ be an odd positive integer, let $k_1,k,\nu$ be as in the previous
lemma, and put $r=k_1+k+2\nu$.
Let $g\in M_{k_1}(\Gamma_0(M))$, $h\in S_{k+\frac12}^{+}(\Gamma_0(4M))$ and $f\in S_{r+\frac12}^+(\Gamma_0(4M))$. Then 
\[\langle f, [U_4 h, g(4z)]_{\nu}\rangle = 2^{k-k_1} 
\langle \widetilde W_4 f, [h,g]_{\nu}\rangle\]
\end{lemma}
\begin{proof}
Since $h\in S_{k+\frac12}^{+}(\Gamma_0(4M))$, $\widetilde W_4 h = 2^{-k}U_4 h$. 
Also,
\[
 (g|_{k_1}W'_4)(z)
 =2^{k_1}\left(g|_{k_1}\mat{n}{m_0}{M}{4}\right)(4z)
 =2^{k_1}g(4z).
\]
Hence
\[
 [U_4h,g(4z)]_\nu=2^{k-k_1}[\widetilde W_4 h,g|_{k_1}W'_4]_\nu.
\]
Using Lemma \ref{lem:4M1} and since $\widetilde W_4$ is a self-adjoint involution, it follows that 
\begin{align*}
 \langle f,[U_4h,g(4z)]_\nu\rangle
 &=2^{k-k_1}\langle f,[\widetilde W_4h,g|_{k_1}W'_4]_\nu\rangle\\
 &=2^{k-k_1}\langle f,\widetilde W_4([h,g]_\nu)\rangle \\
 &= 2^{k-k_1}  \langle \widetilde W_4f,  [h, g]_{\nu}\rangle.  \qedhere
\end{align*}
\end{proof}

We need an analog of the above lemma with $h$ replaced by $\theta \in M_{1/2}(\Gamma_0(4))\subseteq M_{1/2}(\Gamma_0(4M))$. 
For odd $M$, define $\widetilde W_4\theta$ by the same formula, namely
\[
 (\widetilde W_4\theta)(z)\coloneqq\frac{1+i}{\sqrt{2}}\kro{-1}{M}^{3/2}
 \theta|[\mathcal W_4]_{\frac12}(z).
\]
\begin{lemma}\label{lem:theta-W4}
Let $M$ be an odd positive integer.  We have
$\widetilde W_4\theta=\theta=U_4\theta$.
Consequently, for $g\in M_{k_1}(\Gamma_0(M))$ as in
Lemma~\ref{lem:plus-space-inner-product},
\[[\theta, g(4z)]_{\nu}= 2^{-k_1} 
\widetilde W_4([\theta,g]_\nu).\]
\end{lemma}
\begin{proof}
We have 
\[
 \bigl(W'_4,(-i)^{1/2}(2Mz+2)^{1/2}\bigr)
 =\bigl(\mat{0}{-1}{4}{0},(-2iz)^{1/2}\bigr)
  \bigl(\mat{M}{1}{-4n}{-m_0},(-4nz-m_0)^{1/2}\bigr).
\]
Hence, 
\begin{align*}
(\widetilde W_4\theta)(z)
 &=\frac{1+i}{\sqrt{2}}(-i)^{1/2}\kro{-1}{M}^{3/2}
 \theta\big|[(W'_4,(-i)^{1/2}(2Mz+2)^{1/2})]_{\frac12}(z)\\
 &=\kro{-1}{M}^{3/2}(W_4\theta)
 \big|[(\mat{M}{1}{-4n}{-m_0},(-4nz-m_0)^{1/2})]_{\frac12}(z)\\
 &=\kro{-1}{M}^{3/2}\theta
 \big|[(\mat{M}{1}{-4n}{-m_0},(-4nz-m_0)^{1/2})]_{\frac12}(z)\\
&=\kro{-1}{M}^{3/2} \kro{-4n}{-m_0}  (\varepsilon_{-m_0})^{-1}\theta(z) =\kro{-1}{M}^{1/2} (\varepsilon_{M})^{-1}\theta(z) = \theta(z).
\end{align*}
It now follows as in the proof of Lemma~\ref{lem:plus-space-inner-product} that
\[ 
[\theta,g(4z)]_\nu=[\widetilde W_4\theta,2^{-k_1}g|_{k_1}W'_4]_\nu
=2^{-k_1}
\widetilde W_4([\theta,g]_\nu).    \qedhere
\] 
\end{proof}

\begin{proposition}\label{prop4.4}
Let $M$ be an odd positive integer, let $k_1$ be an even positive integer,
and let $\nu$ be a non-negative integer. Let $g\in M_{k_1}(\Gamma_0(M))$
and $f\in S_{k_1+\frac12+2\nu}^{+}(\Gamma_0(4M))$. Then
\[\langle f, [\theta, g(4z)]_{\nu}\rangle = 2^{-2k_1-2\nu} 
\langle U_4 f, [\theta,g]_{\nu}\rangle\]
\end{proposition}
\begin{proof}
Using Lemma~\ref{lem:theta-W4},
\begin{align*}
\langle f, [\theta, g(4z)]_{\nu}\rangle &= 
2^{-k_1}\langle f,\widetilde W_4([\theta,g]_\nu)\rangle \\
&= 2^{-k_1} 
\langle \widetilde W_4 f, [\theta,g]_{\nu}\rangle = 2^{-2k_1-2\nu} 
\langle U_4 f, [\theta,g]_{\nu}\rangle
\end{align*}
where the last equality follows from the plus-space condition,
while the second follows by change of variables, using the facts
that $W'_4$ normalizes $\Gamma_0(4M)$ and
$\widetilde W_4^2f=f$.

\end{proof}

The following lemmas prepare the calculation in Case~2 of the proof of
Proposition~\ref{prop:generalizationProp2.3ofCKZ}. We first establish
identities of lifts and their slash actions without the plus-space
condition, and then apply them to forms in the plus space.

\begin{lemma}[Change of representative]\label{lem:W4-change-representative}
Let $M$ be an odd positive integer, and choose integers $n,m_0,r,s$
satisfying
\[
 4n-Mm_0=1,\qquad 16r-Ms=1.
\]
Put
\[
 \mathcal A_0=
 \left(\mat{4n}{m_0}{4M}{4},(2Mz+2)^{1/2}\right),
 \qquad
 \mathcal A_1=
 \left(\mat{4r}{s}{4M}{16},(2Mz+8)^{1/2}\right).
\]
Here $\mathcal A_0=\mathcal W_4$. We write $A_0=W'_4$ and $A_1$
for the matrix components of $\mathcal A_0$ and $\mathcal A_1$, respectively.
For every positive odd integer $\kappa$ and every
$h\in M_{\kappa/2}(\Gamma_0(4M))$, we have
\[
 h|[\mathcal A_0]_{\kappa/2}
 =h|[\mathcal A_1]_{\kappa/2}.
\]
In particular, for $h\in S_{\kappa/2}(\Gamma_0(4M))$, the
normalization introduced above gives
\begin{align*}
 \widetilde W_4 h
 =\frac{1+i^\kappa}{\sqrt2}\kro{-1}{M}^{(\kappa+2)/2}
   h|[\mathcal A_0]_{\kappa/2} 
=\frac{1+i^\kappa}{\sqrt2}\kro{-1}{M}^{(\kappa+2)/2}
   h|[\mathcal A_1]_{\kappa/2}.
\end{align*}
The same formula applies to $\theta$ with $\kappa=1$, using
the definition preceding Lemma~\ref{lem:theta-W4}.
\end{lemma}

\begin{proof}
The matrix component of $\mathcal A_1\mathcal A_0^{-1}$ is
\[
 \delta=\mat{4r-Ms}{ns-rm_0}{-12M}{16n-Mm_0}\in\Gamma_0(4M).
\]
Put $u=A_0^{-1}\cdot z$. The second component
$\Phi(z)=(2Mu+8)^{1/2}/(2Mu+2)^{1/2}$ satisfies
$\Phi(z)^2=j(\delta,z)$. Both radicands lie in $\fH$, so
$-\pi/2<\arg\Phi(z)<\pi/2$ and hence $\Phi(z)=j(\delta,z)^{1/2}$.

The lower right entry $d=12n+1=4+3Mm_0$ is congruent to $1$ modulo $4$.
Thus $\varepsilon_d=1$ and, by quadratic reciprocity with Shimura's
signed convention (also when $d<0$),
\[
 \kro{-12M}{d}=\kro{3M}{d}=\kro{d}{3M}=\kro{4}{3M}=1.
\]
Hence $v_0(\delta)=1$ and $\mathcal A_1\mathcal A_0^{-1}=\delta^*$.
Since $h|[\delta^*]_{\kappa/2}=h$, the two slash actions agree.
The formulas for $\widetilde W_4 h$ and $\widetilde W_4\theta$ now
follow from their definitions.
\end{proof}

For the following lift calculations, let $M$ be an odd positive integer,
let $\kappa$ be a positive integer with $\kappa\equiv1\pmod4$, and put
\[
 \xi_M\coloneqq\frac{1+i}{\sqrt2}\kro{-1}{M}^{3/2}.
\]
We use $\beta$ and its lift from Section~\ref{sec:conjugated-multipliers},
so $\widetilde\beta^{-1}=(\beta^{-1},(1-2Mz)^{1/2})$.
For $t\in\mathbb R$, write
\[
 \mathcal T_t=\left(\mat{1}{t}{0}{1},1\right),
 \qquad
 \mathcal D=\left(\mat{4}{0}{0}{1},2^{-1/2}\right),
 \qquad
 \mathcal E=\left(\mat{4}{0}{0}{16},2^{1/2}\right).
\]
We write $T_t,D,E$ for the matrix components of
$\mathcal T_t,\mathcal D,\mathcal E$, respectively.
Thus $V_4$ in weight $\kappa/2$ is the slash action of $\mathcal D$:
\[
 (V_4h)(z)=h|[\mathcal D]_{\kappa/2}(z)
 =2^{\kappa/2}h(4z).
\]
For the next lemma, choose the representatives $\mathcal A_0$ and
$\mathcal A_1$ with $n>0$ and $r\geq0$, respectively.
This is possible by adding multiples of $(M,4)$ to $(n,m_0)$ and of
$(M,16)$ to $(r,s)$. In compositions we specify the lift at each step,
since the intermediate function need not be modular on $\Gamma_0(4M)$.

\begin{lemma}[Lift identities for Case~2]\label{lem:case2-lift-identities}
With the notation and assumptions above, let
$h\in M_{\kappa/2}(\Gamma_0(4M))$.
\begin{itemize}
\item[(i)] For the original representative, we have
\begin{equation}\label{eq:beta-original-lift}
 h|[\mathcal A_0\widetilde\beta^{-1}]_{\kappa/2}
 =-i\kro{-1}{M}h|[\mathcal T_{1/2}\mathcal A_0]_{\kappa/2}
\end{equation}
and
\begin{equation}\label{eq:original-lift-composition}
 \xi_M^2\bigl(h|[\mathcal A_0\mathcal D\mathcal A_0]_{\kappa/2}\bigr)(z)
 =2^{-\kappa/2}h\left(\frac{z+\kro{-1}{M}}{4}\right).
\end{equation}
\item[(ii)] For the alternative representative, we have
\begin{equation}\label{eq:beta-alternative-lift}
 h|[\mathcal A_1\widetilde\beta^{-1}]_{\kappa/2}
 =h|[\mathcal T_{1/2}\mathcal A_1]_{\kappa/2}
\end{equation}
and
\begin{equation}\label{eq:alternative-lift-composition}
 \xi_M^2\bigl(h|[\mathcal A_1\mathcal D\mathcal A_1]_{\kappa/2}\bigr)(z)
 =2^{-\kappa/2}h(z/4).
\end{equation}
\end{itemize}
Neither cuspidality nor the plus-space condition is required.
\end{lemma}

\begin{proof}
Write $\mathcal A_\ell=(A_\ell,\varphi_\ell)$ for $\ell=0,1$.
We first prove \eqref{eq:beta-original-lift} and
\eqref{eq:beta-alternative-lift}. The matrix components of
$\mathcal A_\ell\widetilde\beta^{-1}(\mathcal T_{1/2}\mathcal A_\ell)^{-1}$
are, respectively,
\[
 \delta_0=\mat{1-2Mm_0}{\frac{Mm_0(m_0+2)-1}{2}}
               {-8M}{1+2Mm_0+4M},\qquad
 \delta_1=\mat{1-8Ms}{\frac{Ms(s+8)-1}{2}}
               {-128M}{1+8Ms+64M}.
\]
Both belong to $\Gamma_0(4M)$ since $m_0$ and $s$ are odd.
For $u=(T_{1/2}A_\ell)^{-1}\cdot z$, the second component is
\[
 \Phi_\ell(z)=
 \frac{\varphi_\ell(\beta^{-1}\cdot u)(1-2Mu)^{1/2}}{\varphi_\ell(u)},
 \qquad \Phi_\ell(z)^2=j(\delta_\ell,z).
\]
The quotient $\Phi_\ell(z)/j(\delta_\ell,z)^{1/2}$ is continuous
and takes values in $\{1,-1\}$. As $u=iy\to0$ with $y>0$, both
numerator and denominator tend to $1$, so the quotient is $1$.

Write $(c,d)$ for the bottom row of $\delta_\ell$. For $\ell=0$,
$d=8n+4M-1\equiv3\pmod8$, while for $\ell=1$,
$d=128r+64M-7\equiv1\pmod8$. In both cases, $d>0$,
$d\equiv1\pmod M$ and $\kro{c}{d}=\kro{M}{d}$. Quadratic reciprocity gives
$v_0(\delta_0)=-i\kro{-1}{M}$ and $v_0(\delta_1)=1$.
It follows that
\[
 \mathcal A_\ell\widetilde\beta^{-1}
 =(I_2,v_0(\delta_\ell)^{-1})\delta_\ell^*\mathcal T_{1/2}\mathcal A_\ell.
\]
The two identities follow since $h|[\delta_\ell^*]_{\kappa/2}=h$
and $v_0(\delta_\ell)^\kappa=v_0(\delta_\ell)$.

For \eqref{eq:original-lift-composition} and
\eqref{eq:alternative-lift-composition}, put $t_0=-m_0$ and $t_1=0$.
Direct multiplication gives $A_\ell DA_\ell=\gamma_\ell ET_{t_\ell}$,
where
\[
 \gamma_0=\mat{16n^2+4n-1}{2nm_0(2n+1)}{4M(4n+1)}{16n^2+4n-1},
 \qquad
 \gamma_1=\mat{16r^2+Ms}{s(r+1)}{16M(r+1)}{Ms+16}.
\]
Both matrices belong to $\Gamma_0(4M)$. Write $(c_\ell,d_\ell)$ for the
bottom row of $\gamma_\ell$. Since $n>0$ and $r\geq0$, we have
$c_\ell,d_\ell>0$ for $\ell=0,1$.
The second component of $\mathcal A_\ell\mathcal D\mathcal A_\ell$ is
\[
 P_\ell(z)=2^{-1/2}\varphi_\ell(DA_\ell\cdot z)\varphi_\ell(z),
 \qquad P_\ell(z)^2=2j\left(\gamma_\ell,\frac{z+t_\ell}{4}\right).
\]
Both square roots in $P_\ell(z)$ have arguments in $(0,\pi/2)$,
so $\im P_\ell(z)>0$. Since
$\im\bigl(2j(\gamma_\ell,(z+t_\ell)/4)\bigr)=c_\ell\im(z)/2>0$,
the chosen square root also has positive imaginary part. Thus
\[
 P_\ell(z)=2^{1/2}j\left(\gamma_\ell,\frac{z+t_\ell}{4}\right)^{1/2}.
\]
The group law now gives
\[
 \mathcal A_\ell\mathcal D\mathcal A_\ell
 =(I_2,v_0(\gamma_\ell)^{-1})\gamma_\ell^*\mathcal E\mathcal T_{t_\ell}.
\]

Now $d_0=16n^2+4n-1$ and $d_1=Ms+16=16r+15$ are both
congruent to $3$ modulo $4$, and congruent to $1$ and $16$ modulo $M$,
respectively. Hence $\kro{M}{d_\ell}=\kro{-1}{M}$ by quadratic reciprocity.
Moreover,
\[
 \kro{4n+1}{d_0}=\kro{d_0}{4n+1}=\kro{-1}{4n+1}=1,
 \qquad
 \kro{16(r+1)}{d_1}=\kro{d_1+1}{d_1}=1.
\]
Thus $v_0(\gamma_\ell)=-i\kro{-1}{M}$ for $\ell=0,1$.
Since $\xi_M^2=i\kro{-1}{M}$ and $\kappa\equiv1\pmod4$, we have
$\xi_M^2v_0(\gamma_\ell)^\kappa=1$. By modularity,
\[
 \xi_M^2\bigl(h|[\mathcal A_\ell\mathcal D\mathcal A_\ell]_{\kappa/2}\bigr)(z)
 =2^{-\kappa/2}h\left(\frac{z+t_\ell}{4}\right).
\]
For $\ell=0$, use $-m_0\equiv M^{-1}\equiv M\equiv\kro{-1}{M}\pmod4$
and $h(z+1)=h(z)$ to obtain \eqref{eq:original-lift-composition}.
For $\ell=1$ this is \eqref{eq:alternative-lift-composition}.
\end{proof}

We now impose the plus-space condition to obtain the Fourier expansions
needed in Case~2.
\begin{lemma}[Fourier expansions at $\beta$]\label{lem:case2-expansions}
Let $M$ be an odd positive integer, let $k,\nu$ be nonnegative
integers with $k$ even, put $\kappa=2k+4\nu+1$, and let
\[
 f(z)=\sum_{\ell\geq1}c(\ell)q^\ell
 \in S_{k+\frac12+2\nu}^{+}(\Gamma_0(4M)).
\]
Then
\begin{equation}\label{eq:case2-f-expansion}
 \bigl((U_4f)|[\widetilde\beta^{-1}]_{\kappa/2}\bigr)(z)
 =f(z/4)-(U_4f)(z)
 =\sum_{\substack{\ell\geq1\\\ell\equiv1\pmod4}}
   c(\ell)q^{\ell/4}.
\end{equation}
Also,
\begin{equation}\label{eq:case2-theta-expansion}
 \bigl(\theta|[\widetilde\beta^{-1}]_{\frac12}\bigr)(z)
 =\theta(z/4)-\theta(z)
 =\sum_{\substack{j\in\mathbb Z\\j\ \mathrm{odd}}}q^{j^2/4}.
\end{equation}
\end{lemma}

\begin{proof}
Take $h=f$ with $\kappa=2k+4\nu+1$, or $h=\theta$ with $\kappa=1$.
In both cases the Fourier support is contained in $0,1\pmod4$, so
$h(z)+h(z+1/2)=2(U_4h)(4z)$. By the plus-space condition for $f$
and Lemma~\ref{lem:theta-W4} for $\theta$, we have
$U_4h=2^{(\kappa-1)/2}\widetilde W_4h$. The identity
$\widetilde W_4h=\xi_M\,h|[\mathcal A_\ell]_{\kappa/2}$
holds by definition for $\ell=0$ and by
Lemma~\ref{lem:W4-change-representative} for $\ell=1$.
Thus, for $\ell=0,1$,
\[
 h|[\mathcal T_{1/2}]_{\kappa/2}
 =2^{1-\kappa/2}V_4 U_4h-h
 =\sqrt2\,\xi_M h|[\mathcal A_\ell\mathcal D]_{\kappa/2}-h.
\]
Apply $|[\mathcal A_\ell]_{\kappa/2}$ to this identity and multiply
by $2^{(\kappa-1)/2}\xi_M$.

\smallskip
\noindent\emph{Original representative.}
For $\ell=0$, \eqref{eq:beta-original-lift} and
\eqref{eq:original-lift-composition} give
\[
 \bigl((U_4h)|[\widetilde\beta^{-1}]_{\kappa/2}\bigr)(z)
 =-i\kro{-1}{M}
 \left(h\left(\frac{z+\kro{-1}{M}}{4}\right)-(U_4h)(z)\right).
\]
The terms with indices divisible by $4$ cancel. For indices congruent
to $1$ modulo $4$, the translation contributes the factor
$i\kro{-1}{M}$, which cancels the prefactor. This gives
$h(z/4)-(U_4h)(z)$.

\smallskip
\noindent\emph{Alternative representative.}
For $\ell=1$, \eqref{eq:beta-alternative-lift} and
\eqref{eq:alternative-lift-composition} give directly
\[
 \bigl((U_4h)|[\widetilde\beta^{-1}]_{\kappa/2}\bigr)(z)
 =h(z/4)-(U_4h)(z).
\]
Either calculation yields \eqref{eq:case2-f-expansion} for $h=f$
and \eqref{eq:case2-theta-expansion} for $h=\theta$, since $U_4\theta=\theta$.
\end{proof}

We would now like to prove the following generalization of Proposition 2.3 of \cite{CKZ24}. 
\begin{proposition} \label{prop:generalizationProp2.3ofCKZ}
Let $M$ be an odd positive integer, let $k\ge 4$ be an even integer, and let
$\nu$ be a non-negative integer. Let $f=\sum_{n=1}^\inf c(n)\, q^{n}\in S_{k+\frac12+2\nu}^{+}(\Gamma_0(4M))$. 
Let $m$ be a positive integer and $P_{k,m}^{\Gamma_0(M)}$ be the Poincar\'e series of weight $k$, index $m$ and level $M$. Then,
\begin{align*}
\langle f, [\theta, P_{k,m}^{\Gamma_0(M)}(4z)]_{\nu}\rangle  &= 
\frac{3}{[\SL_2(\Z):\Gamma_0(4M)]}  \frac{\Gamma(k+2\nu-\frac{1}{2})}{2^{2k+4\nu} \pi^{k+2\nu-\frac{1}{2}}} \\
& \qquad \quad \sum_{\mu=0}^\nu (-4m)^\mu \begin{pmatrix}
        \nu \\ \mu
    \end{pmatrix} \frac{\Gamma(\frac{1}{2}+\nu) \, \Gamma(k+\nu)}{\Gamma(\frac{1}{2}+\nu-\mu)\, \Gamma(k+\mu)} 
    \sum_{n\in\Z} n^{2\nu-2\mu}\frac{c(4m+n^2)}{(4m+n^2)^{k+2\nu-\frac{1}{2}}}. 
\end{align*}
\end{proposition}
For $M=1$, the index $[\SL_2(\Z):\Gamma_0(4M)]=6$ and the above expression matches exactly Proposition 2.3 of \cite{CKZ24}.

\begin{proof}
Put $\kappa=2k+4\nu+1$. We will apply Proposition~\ref{prop4.4} to
suitable Poincar\'e series.
Observe that 
\[P_{k,m}^{\Gamma_0(M)}(z)  = \sum_{\gamma\in \Gamma_0(4M)\bs \Gamma_0(M)} P_{k,m}^{\Gamma_0(4M)}|[\gamma]_k(z).\]
We simply denote $P_{k,m}^{\Gamma_0(M)}$ as $P$ and $P_{k,m}^{\Gamma_0(4M)}$ as $P_1$. 
Applying Proposition~\ref{prop4.4} to $g=P$, we get 
\[\langle f, [\theta, P(4z)]_{\nu}\rangle 
= 2^{-2k-2\nu} \langle U_4 f, [\theta,P]_{\nu}\rangle 
=  2^{-2k-2\nu} \langle U_4 f, [\theta, \sum_{\gamma\in \Gamma_0(4M)\bs \Gamma_0(M)}  P_1|[\gamma]_k ]_{\nu}\rangle.\]
The index $[\Gamma_0(M):\Gamma_0(4M)]=6$ and the  representatives of $\Gamma_0(4M)\bs \Gamma_0(M)$ are  given by $\smallmat{1}{0}{4M}{1}$, $\smallmat{1}{0}{2M}{1}$, and $\smallmat{1}{0}{M}{1}\smallmat{1}{j}{0}{1}$, $j$ mod $4$ \footnote{The representatives of $\Gamma_0(4)\backslash \Gamma(1)$ are chosen as $\smallmat{1}{0}{4}{1}$, $\smallmat{1}{0}{2}{1}$, $\smallmat{1}{0}{1}{1} \smallmat{1}{j}{0}{1}$, $j\pmod 4$, see \cite{CKZ24}*{p.5034}.
Hence, this fact follows from $\SL_2(\Z/N\Z)\simeq \prod_{p\mid N} \SL_2(\Z/p^{e_p}\Z)$, where $N=\prod_p p^{e_p}$.}. 
For each of the coset representatives $\gamma$ above, we analyze $\langle U_4 f, [\theta,   P_1|[\gamma]_k ]_{\nu}\rangle$, which is well defined on
$\Gamma_0(4M)\cap\gamma^{-1}\Gamma_0(4M)\gamma$.
For the first two representatives, this intersection is
$\Gamma_0(4M)$, since both normalize $\Gamma_0(4M)$.
For $\gamma_j=\smallmat{1}{j}{M}{1+jM}$, $0\leq j\leq3$, we have
\[
\Gamma_0(4M)\cap\gamma_j^{-1}\Gamma_0(4M)\gamma_j
=\Gamma_0^0(4M).
\]
Indeed, for $\alpha=\smallmat{a}{b}{c}{d}\in\Gamma_0(4M)$,
the lower left entry of $\gamma_j\alpha\gamma_j^{-1}$ is
\[
(1+jM)^2c+M(1+jM)(a-d)-M^2b
\equiv -M^2b\pmod{4M},
\]
since $a\equiv d\pmod 4$. As $M$ is odd, this is divisible
by $4M$ if and only if $4\mid b$.

Since all six summands are modular on $\Gamma_0^0(4M)$, 
we may separate the summands in the Petersson inner product.
Since the Petersson inner products are normalized with respect
to the index of the group, we evaluate them individually on
$\Gamma_0(4M)$ in Cases~1 and~2 and on $\Gamma_0^0(4M)$
in Case~3.

\noindent{\bf Case 1.} $\gamma = \smallmat{1}{0}{4M}{1}$: 
This case is simple. Since $P_1 \in M_{k}(\Gamma_0(4M))$, we have $P_1| [\gamma]_{k} = P_1$, 
and so 
\begin{align*}
\langle U_4 f, [\theta,   P_1|[\gamma]_k ]_{\nu}\rangle 
= \langle U_4 f, [\theta,   P_1 ]_{\nu}\rangle. \end{align*}

We apply Zagier's formula (Proposition~\ref{prop:CKZ2.2}) to $U_4 f$ and $\theta$ with $\Gamma=\Gamma_0(4M)$ and $w=1$; indeed, if $f= \sum_{n=1}^\inf c(n)\, q^{n}$, then 
$U_4 f= \sum_{n=1}^\inf c(4n)\, q^{n}$, and $\theta=\sum_{n\in \Z}q^{n^2}$, 
thus, 
\begin{align*}
\langle U_4 f, [\theta,   P_1 ]_{\nu}\rangle &= 
\frac{1}{[\SL_2(\Z):\Gamma_0(4M)]}\frac{\Gamma(k+2\nu-\frac{1}{2})}{2^{2\nu}\pi^{k+2\nu-\frac{1}{2}}} \sum_{\mu=0}^\nu (-4m)^\mu \begin{pmatrix}
        \nu \\ \mu
    \end{pmatrix} \frac{\Gamma(\frac{1}{2}+\nu) \, \Gamma(k+\nu)}{\Gamma(\frac{1}{2}+\nu-\mu)\, \Gamma(k+\mu)} \\
    & \sum_{n\in2\Z} n^{2\nu-2\mu}\frac{c(4m+n^2)}{(4m+n^2)^{k+2\nu-\frac{1}{2}}},
\end{align*}
and so the contribution of this case in $\langle f, [\theta, P(4z)]_{\nu}\rangle$ is given by  $2^{-2k-2\nu}$ times the term in the RHS above. 
\vskip 2mm

\noindent{\bf Case 2.} $\gamma=\beta=\smallmat{1}{0}{2M}{1}$:
Applying Lemma~\ref{lem:beta-multiplier} in weights $1/2$ and $\kappa/2$,
respectively, gives
\[
 \theta|_{\frac12}\beta^{-1}
 \in M_{\frac12}\bigl(\Gamma_0(4M),v_\beta\bigr)
 \quad\text{and}\quad
 (U_4 f)|_{\kappa/2}\beta^{-1}
 \in S_{\kappa/2}\bigl(\Gamma_0(4M),v_\beta^\kappa\bigr).
\]
By Lemma~\ref{lem:vrho}(i)--(ii), $v_\beta^4=1$, so
$v_\beta^\kappa=v_\beta$ since $\kappa\equiv1\pmod4$.
Thus $v_\beta(T)=i$ gives the cusp parameter $\delta=1/4$ at infinity
for both transformed forms.
Since $\beta$ normalizes $\Gamma_0(4M)$ and the Rankin--Cohen bracket
commutes with the slash action, the change of variables
$z=\beta^{-1}\cdot u$ gives
\[
 \langle U_4 f,[\theta,P_1|[\beta]_k]_\nu\rangle
 =\bigl\langle (U_4 f)|_{\kappa/2}\beta^{-1},
 [\theta|_{\frac12}\beta^{-1},P_1]_\nu\bigr\rangle.
\]
By Lemma~\ref{lem:case2-expansions}, the Fourier expansions required here are
\[
 \bigl((U_4f)|[\widetilde\beta^{-1}]_{\kappa/2}\bigr)(z)
 =\sum_{\substack{\ell\geq1\\\ell\equiv1\pmod4}}
   c(\ell)q^{\ell/4},
 \qquad
 \bigl(\theta|[\widetilde\beta^{-1}]_{\frac12}\bigr)(z)
 =\sum_{\substack{j\in\mathbb Z\\j\ \mathrm{odd}}}q^{j^2/4}.
\]
Here the ordinary slash by $\beta^{-1}$ agrees with
the slash action of $\widetilde\beta^{-1}$, as in
Lemma~\ref{lem:beta-multiplier}.

Applying Proposition~\ref{prop:CKZ2.2}, we get that the contribution of this case in $\langle f, [\theta, P(4z)]_{\nu}\rangle$ is given by  $2^{-2k-2\nu}$ times
\begin{multline*}
\langle U_4 f,[\theta,P_1|[\beta]_k]_{\nu}\rangle
=\frac{1}{[\SL_2(\Z):\Gamma_0(4M)]}\frac{\Gamma(k+2\nu-\frac{1}{2})}{2^{2\nu}\pi^{k+2\nu-\frac{1}{2}}}\\
{}\times\sum_{\mu=0}^\nu (-4m)^\mu \begin{pmatrix}
        \nu \\ \mu
    \end{pmatrix} \frac{\Gamma(\frac{1}{2}+\nu) \, \Gamma(k+\nu)}{\Gamma(\frac{1}{2}+\nu-\mu)\, \Gamma(k+\mu)}
    \sum_{n\text{ odd }} n^{2\nu-2\mu}\frac{c(4m+n^2)}{(4m+n^2)^{k+2\nu-\frac{1}{2}}}.
\end{multline*}

\vskip 2mm
\noindent{\bf Case 3.} $\gamma_j=\smallmat{1}{0}{M}{1}\smallmat{1}{j}{0}{1}$, $0\leq j\leq3$:
Recall from Section~\ref{sec:conjugated-multipliers} that
$\omega=\smallmat{1}{0}{M}{1}$, so $\gamma_j=\omega T^j$.
Since $\widetilde{\gamma_j}=\widetilde\omega\mathcal T_j$, we have
$\widetilde{\gamma_j}^{-1}=\mathcal T_{-j}\widetilde\omega^{-1}$.
By the periodicity of $U_4f$ and $\theta$,
\[
 (U_4f)|[\widetilde{\gamma_j}^{-1}]_{\kappa/2}
 =(U_4f)|[\widetilde\omega^{-1}]_{\kappa/2},
 \qquad
 \theta|[\widetilde{\gamma_j}^{-1}]_{\frac12}
 =\theta|[\widetilde\omega^{-1}]_{\frac12}.
\]
By Lemma~\ref{lem:omega-multiplier}, both transformed forms
are modular on $\Gamma_0^0(4M)$ and have cusp parameter $\delta=0$ at
infinity.  Moreover, $\langle -I_2, T^4\rangle\backslash\Gamma_0^0(4M)$ is in
bijection with
\[
  \{(c,d):c\equiv0\pmod{4M},\ (c,d)=1\}/\{\pm1\},
\]
and hence has the same representatives as
$\Gamma_0(4M)_\infty\backslash\Gamma_0(4M)$.  Thus
\[
 P_1=P_{k,m}^{\Gamma_0(4M)}=P_{k,4m}^{\Gamma_0^0(4M)}.
\]

For the original representative, multiplication in $\cG$ gives
\[
 \mathcal A_0\widetilde\omega^{-1}
 =\bigl(W'_4,(2Mz+2)^{1/2}\bigr)
  \bigl(\omega^{-1},(1-Mz)^{1/2}\bigr)
 =\left(\mat{1}{m_0}{0}{4},2^{1/2}\right).
\]
Since $\kappa\equiv1\pmod4$, the normalizing factor in $\widetilde W_4$
is the same $\xi_M$ as in Lemma~\ref{lem:case2-lift-identities}.
By the plus-space condition,
\begin{align*}
 \bigl((U_4f)|[\widetilde\omega^{-1}]_{\kappa/2}\bigr)(z)
 &=2^{k+2\nu}\bigl((\widetilde W_4 f)|[\widetilde\omega^{-1}]_{\kappa/2}\bigr)(z)\\
 &=2^{k+2\nu}\xi_M\bigl(f|[\mathcal A_0\widetilde\omega^{-1}]_{\kappa/2}\bigr)(z)\\
 &=2^{-1/2}\xi_M f\left(\frac{z+m_0}{4}\right)\\
 &=2^{-1/2}\xi_M\sum_{n=1}^{\infty}c(n)e^{\frac{-2\pi i n M}{4}}q^{n/4},
\end{align*}
where we used $-m_0\equiv M^{-1}\equiv M\pmod4$. 

 The same calculation in weight $1/2$, using
$\widetilde W_4\theta=U_4\theta=\theta$, gives
\[
 \bigl(\theta|[\widetilde\omega^{-1}]_{\frac12}\bigr)(z)
 =2^{-1/2}\xi_M\sum_{n\in\Z}e^{\frac{-2\pi i n^2 M}{4}}q^{n^2/4}.
\]

Thus, for each $\gamma_j$, $0\leq j\leq 3$, we have
\begin{align*}
 \langle U_4f,[\theta,P_1|[\gamma_j]_k]_\nu\rangle
 &=\bigl\langle (U_4f)|[\widetilde{\gamma_j}^{-1}]_{\kappa/2},
 [\theta,P_1|[\gamma_j]_k]_\nu
 \big|[\widetilde{\gamma_j}^{-1}]_{\kappa/2}\bigr\rangle\\
 &=\bigl\langle (U_4f)|[\widetilde{\gamma_j}^{-1}]_{\kappa/2},
 [\theta|[\widetilde{\gamma_j}^{-1}]_{\frac12},P_1]_\nu\bigr\rangle\\
 &=\bigl\langle (U_4f)|[\widetilde\omega^{-1}]_{\kappa/2},
 [\theta|[\widetilde\omega^{-1}]_{\frac12},
 P_{k,4m}^{\Gamma_0^0(4M)}]_\nu\bigr\rangle.
\end{align*}
The first equality follows by a change of variables,
since $\Gamma_0^0(4M)$ is normal in $\Gamma_0(M)$.
The second follows from the fact that the Rankin--Cohen
bracket commutes with the slash operator, and the last
from the observations above.

Applying Proposition~\ref{prop:CKZ2.2}, the contribution of this case in $\langle f, [\theta, P(4z)]_{\nu}\rangle$ is given by  $4 \cdot 2^{-2k-2\nu}$ times 
the following expression.  Here the two scalar factors are complex
conjugates in the Petersson inner product; since $|\xi_M|=1$, their product
contributes only the factor $1/2$:
\begin{align*}
&2^{-1} \frac{4^{k+\frac12+\nu}}{[\SL_2(\Z):\Gamma_0^0(4M)]}\frac{\Gamma(k+2\nu-\frac{1}{2})}{(4\pi)^{k+2\nu-\frac{1}{2}}} \sum_{\mu=0}^\nu (-4m)^\mu \begin{pmatrix}
        \nu \\ \mu
    \end{pmatrix} \frac{\Gamma(\frac{1}{2}+\nu) \, \Gamma(k+\nu)}{\Gamma(\frac{1}{2}+\nu-\mu)\, \Gamma(k+\mu)}\\
&\qquad\times\sum_{n\in\Z} n^{2\nu-2\mu}\frac{c(4m+n^2)}{(4m+n^2)^{k+2\nu-\frac{1}{2}}}.
\end{align*}

The map $\smallmat{a}{b}{c}{d}\mapsto a^{-1}b\pmod4$ induces an
isomorphism $\Gamma_0^0(4M)\backslash\Gamma_0(4M)\simeq\Z/4\Z$.
In particular, $T^j$, $0\leq j\leq3$, form a complete set of coset
representatives, and
$[\SL_2(\Z):\Gamma_0^0(4M)]=4[\SL_2(\Z):\Gamma_0(4M)]$.
Thus, the total contribution of Case 3 is $2^{-2k-2\nu}$ times 
\begin{align*}
&\frac{2}{[\SL_2(\Z):\Gamma_0(4M)]}\frac{\Gamma(k+2\nu-\frac{1}{2})}{2^{2\nu} \pi^{k+2\nu-\frac{1}{2}}} \sum_{\mu=0}^\nu (-4m)^\mu \begin{pmatrix}
        \nu \\ \mu
    \end{pmatrix} \frac{\Gamma(\frac{1}{2}+\nu) \, \Gamma(k+\nu)}{\Gamma(\frac{1}{2}+\nu-\mu)\, \Gamma(k+\mu)}\\
&\qquad\times\sum_{n\in\Z} n^{2\nu-2\mu}\frac{c(4m+n^2)}{(4m+n^2)^{k+2\nu-\frac{1}{2}}}.
\end{align*}

Cases 1 and 2 combine to give one sum over all \(n\in\mathbb Z\), while Case 3 gives twice the same sum. Their total is therefore three times the common expression. Thus,  
\begin{align*}
\langle f, [\theta, P(4z)]_{\nu}\rangle  = &
\frac{3}{[\SL_2(\Z):\Gamma_0(4M)]}  \frac{\Gamma(k+2\nu-\frac{1}{2})}{2^{2k+4\nu} \pi^{k+2\nu-\frac{1}{2}}} \\
& \qquad \quad \sum_{\mu=0}^\nu (-4m)^\mu \begin{pmatrix}
        \nu \\ \mu
    \end{pmatrix} \frac{\Gamma(\frac{1}{2}+\nu) \, \Gamma(k+\nu)}{\Gamma(\frac{1}{2}+\nu-\mu)\, \Gamma(k+\mu)} 
    \sum_{n\in\Z} n^{2\nu-2\mu}\frac{c(4m+n^2)}{(4m+n^2)^{k+2\nu-\frac{1}{2}}}. 
\end{align*}
\end{proof}

Let $M$, $k$ and $\nu$ be as in Proposition~\ref{prop:generalizationProp2.3ofCKZ}.
For $g(z)=\sum_{n\geq1}c_g(n)q^n\in S^+_{k+\frac12+2\nu}(\Gamma_0(4M))$
and $m\in\Z_{>0}$, define
\begin{align}
 \ell_\nu(g,m)
 &\coloneqq
 \frac{\Gamma(k+2\nu-\frac12)}
 {4(4\pi)^{2\nu+\frac12}\Gamma(k-1)}
 \sum_{\mu=0}^{\nu}(-4m)^\mu\binom{\nu}{\mu}
 \frac{\Gamma(\frac12+\nu)\Gamma(k+\nu)}
 {\Gamma(\frac12+\nu-\mu)\Gamma(k+\mu)} \notag\\
 &\hspace{35mm}\times
 \sum_{n\in\Z}n^{2\nu-2\mu}
 \frac{c_g(4m+n^2)}{(4m+n^2)^{k+2\nu-\frac12}}.
 \label{eq:ell-nu-level-M}
\end{align}
This is the same functional as in \cite{CKZ24}. 

\begin{theorem}[Analogue of \cite{CKZ24}, Theorem~2.4]
\label{thm:CKZ2.4-level-M}
Let $M$ be an odd positive integer, let $k\geq4$ be even, and
let $\nu\in\Z_{\geq0}$.  Let
$\{f_1,\ldots,f_d\}$ be an orthogonal basis of
$S_k(\Gamma_0(M))$ with real Fourier coefficients, where
$f_j(z)=\sum_{n=1}^{\infty}a_j(n)q^n$,
and let $\{g_1,\ldots,g_e\}$ be an orthogonal basis of
$S^+_{k+\frac12+2\nu}(\Gamma_0(4M))$ with real Fourier coefficients, where
$g_r(z)=\sum_{n=1}^{\infty}c_r(n)q^n$.  Then, for
every $m\in\Z_{>0}$,
\[
 \sum_{j=1}^{d}
 \frac{a_j(m)}{m^{k-1}\langle f_j,f_j\rangle}
 [\theta,f_j(4z)]_\nu
 =
 \sum_{r=1}^{e}
 \frac{\ell_\nu(g_r,m)}{\langle g_r,g_r\rangle}g_r.
\]
\end{theorem}

\begin{proof}
Put $I_M=[\SL_2(\Z):\Gamma_0(M)]$ and
$J_M=[\SL_2(\Z):\Gamma_0(4M)]$.  Since $M$ is odd, $J_M=6I_M$.
Since the $a_j(m)$ are real, Proposition~\ref{prop:poincare} and
orthogonality give
\[
 P_{k,m}^{\Gamma_0(M)}
 =\frac{\Gamma(k-1)}{I_M(4\pi m)^{k-1}}
 \sum_{j=1}^{d}\frac{a_j(m)}{\langle f_j,f_j\rangle}f_j.
\]
Setting $H_m(z)\coloneqq[\theta,P_{k,m}^{\Gamma_0(M)}(4z)]_\nu$, we obtain
\begin{equation}\label{eq:linear-combination-H}
 \sum_{j=1}^{d}
 \frac{a_j(m)}{m^{k-1}\langle f_j,f_j\rangle}
 [\theta,f_j(4z)]_\nu
 =\frac{I_M(4\pi)^{k-1}}{\Gamma(k-1)}H_m(z).
\end{equation}
Since $P_{k,m}^{\Gamma_0(M)}$ is cuspidal, the same argument as in the
proof of Proposition~\ref{prop:shimura-bracket} shows that
$H_m\in S^+_{k+\frac12+2\nu}(\Gamma_0(4M))$.

Apply Proposition~\ref{prop:generalizationProp2.3ofCKZ} with $f=g_r$.
After multiplying its right-hand side by the scalar in
\eqref{eq:linear-combination-H}, the constant
outside the two sums becomes
\begin{align*}
 &\frac{I_M(4\pi)^{k-1}}{\Gamma(k-1)}
 \frac{3}{J_M}
 \frac{\Gamma(k+2\nu-\frac12)}
 {2^{2k+4\nu}\pi^{k+2\nu-\frac12}}\\
 &\hspace{20mm}=
 \frac{\Gamma(k+2\nu-\frac12)}
 {4(4\pi)^{2\nu+\frac12}\Gamma(k-1)}.
\end{align*}
This is precisely the prefactor in \eqref{eq:ell-nu-level-M}.
Since each $g_r$ has real Fourier coefficients, $\ell_\nu(g_r,m)$ is real.
Expanding $H_m$ in the orthogonal basis $\{g_r\}$ now yields the asserted
identity.
\end{proof}

\begin{corollary}[Analogue of \cite{CKZ24}, Corollary~2.5, in Shimura-map form]
\label{cor:CKZ2.5-level-M}
Under the hypotheses of Theorem~\ref{thm:CKZ2.4-level-M},
\[
 \sum_{j=1}^{d}
 \frac{a_j(m)}{m^{k-1}\langle f_j,f_j\rangle}
 \cS_1\bigl([\theta,f_j(4z)]_\nu\bigr)
 =
 \sum_{r=1}^{e}
 \frac{\ell_\nu(g_r,m)}{\langle g_r,g_r\rangle}\cS_1(g_r).
\]
\end{corollary}

\begin{proof}
Apply the linear map $\cS_1$ to
Theorem~\ref{thm:CKZ2.4-level-M}.
\end{proof}

\begin{remark}\label{rem:level}
Unlike the level-one setting of \cite{CKZ24}, the Poincar\'e series
$P_{k,m}^{\Gamma_0(M)}$ and the form
$[\theta,P_{k,m}^{\Gamma_0(M)}(4z)]_\nu$ need not belong to the
corresponding newspaces.  Consequently, the preceding identity cannot in
general be rewritten solely in terms of brackets of integral-weight
newforms by applying Proposition~\ref{prop:shimura-bracket}.  Moreover, the newspace correspondence \cite{Koh82}
\[
 S^{+,\mathrm{new}}_{k+\frac12+2\nu}(\Gamma_0(4M))
 \simeq S^{\mathrm{new}}_{2k+4\nu}(\Gamma_0(M)),
\]
which holds when $M$ is square-free, need not be realized by
the map $\cS_1$.  We therefore retain the identity in
Shimura-map form.

In particular, no square-free hypothesis on $M$ is required in
Theorem~\ref{thm:CKZ2.4-level-M} or Corollary~\ref{cor:CKZ2.5-level-M}.
\end{remark}

\section{An example in weight \texorpdfstring{$13/2$}{13/2} and level \texorpdfstring{$12$}{12}}
\label{sec:rc-level12-example}

We specialize Theorem~\ref{thm:CKZ2.4-level-M} and
Corollary~\ref{cor:CKZ2.5-level-M} to $M=3$, $k=6$, and $\nu=0$.
Since $S_6(\Gamma_0(3))$ is one-dimensional, the theorem gives the
expansion of a single theta product in the three-dimensional space
$S^+_{13/2}(\Gamma_0(12))$. We compute this expansion in two bases.
The first describes the images under the first Shimura map, and the
second gives the values of the functionals $\ell_0(\,\cdot\,,m)$.

\subsection{The theta product and the two oldforms}

Let $\eta$ be the Dedekind eta function and $\Delta(z)=\sum_{n\geq1}\tau(n)q^n \in S_{12}(\Gamma(1))$ be the Ramanujan Delta function. Put $\Delta_3(z)=\Delta(3z)$.  
The unique normalized newforms $f$ and $F$ of level $3$ and weights $6$ and
$12$, respectively, have expansions
\begin{align*}
 f(z)&=\eta(z)^6\eta(3z)^6=\sum_{n\geq1}a_f(n)q^n
       =q-6q^2+9q^3+4q^4+O(q^5),\\
 F(z)&=q+78q^2-243q^3+4036q^4+O(q^5).
\end{align*}
Then
\[
 [\theta,\widetilde f]_0(z)=\theta(z)f(4z)
     =q^4+2q^5-4q^8-12q^9-3q^{12}+20q^{13}+O(q^{16}).
\]
By Proposition~\ref{prop:shimura-bracket},
$\cS_1^{(12)}([\theta,\widetilde f]_0)=f^2$. In the basis
$\{\Delta,\Delta_3,F\}$ of $S_{12}(\Gamma_0(3))$, we have
\begin{equation}
 \label{eq:rc12-square}
 102f^2=F-\Delta-729\Delta_3.
\end{equation}

Let $g_\Delta\in S^+_{13/2}(\Gamma_0(4))$ correspond to $\Delta$,
with $c_{g_\Delta}(1)=1$. At level $12$, Kohnen's newform theory \cite{Koh82}
gives a two-dimensional oldspace and a one-dimensional newspace
corresponding to $F$. 
By comparison of $\cS_1^{(4)}$ and $\cS_1^{(12)}$, we have
\[
 \cS_1^{(4)}(g_\Delta)=\Delta,\qquad
 \cS_1^{(12)}(g_\Delta)=\Delta-3^5\Delta_3.
\]
The other oldform is obtained by applying $U_9$, which
preserves the plus-space condition since $9\equiv1\pmod4$:
\[
 u=U_9g_\Delta=\sum_{n\geq1}c_{g_\Delta}(9n)q^n,\qquad
 \cS_1^{(12)}(u)=U_3\cS_1^{(12)}(g_\Delta).
\]
The second equality follows directly from the
Fourier-coefficient formula defining $\cS_1^{(12)}$
(cf. \cite{Pur14}*{Proposition~3.2}).
Since $U_3\Delta=252\Delta-3^{11}\Delta_3$ and
$U_3\Delta_3=\Delta$, we obtain $\cS_1^{(12)}(u)=9\Delta-3^{11}\Delta_3$.
Consequently the two forms
\begin{equation}
 \label{eq:rc12-old-lifts}
 h_{\Delta_3}=\frac{9g_\Delta-u}{174960},\qquad
 h_\Delta=g_\Delta+243h_{\Delta_3}=\frac{729g_\Delta-u}{720}
\end{equation}
satisfy $\cS_1^{(12)}(h_\Delta)=\Delta$ and $\cS_1^{(12)}(h_{\Delta_3})=\Delta_3$.

These two images span the oldspace in weight $12$. By
\eqref{eq:rc12-square}, $\cS_1^{(12)}([\theta,\widetilde f]_0)$ also has a nonzero $F$-component.
Both spaces have dimension three, so $\cS_1^{(12)}$ is an isomorphism in this
example. By Hecke equivariance away from $6$, it maps $S_{13/2}^{+,\text{new}}(\Gamma_0(12))$
onto $\C F$. Its generator $g_F$, normalized by $c_{g_F}(1)=1$,
therefore satisfies $\cS_1^{(12)}(g_F)=F$. Pulling back
\eqref{eq:rc12-square} now gives
\begin{equation}
 \label{eq:rc12-product-lifts}
 102[\theta,\widetilde f]_0=g_F-h_\Delta-729h_{\Delta_3}.
\end{equation}

\subsection{The orthogonal expansion}

To apply Theorem~\ref{thm:CKZ2.4-level-M}, we orthogonalize the two
oldforms. Put $G=\langle g_\Delta,g_\Delta\rangle$ and
$H=\langle g_F,g_F\rangle$. We first compute
$\langle u,g_\Delta\rangle$ and $\langle u,u\rangle$.
By \cite{BP20}*{Corollary~4.3 and Propositions~4.6--4.7},
$\widetilde W_9$ is a self-adjoint involution, and
$Q\coloneqq 3^{-5}U_9\widetilde W_9$ is self-adjoint and satisfies
$(Q-3)(Q+1)=0$. Since both $Q$ and $\widetilde W_9$ are invertible,
so is $U_9=3^5Q\widetilde W_9$. Since $g_\Delta$ comes from level $4$, we have
$Qg_\Delta=3g_\Delta$. Thus, 
$U_9\widetilde W_9g_\Delta=729g_\Delta$. The coefficient formula for
$T_9g_\Delta=\tau(3)g_\Delta=252g_\Delta$, at indices divisible
by $9$, gives $U_9u=252u-3^{11}g_\Delta$. Cancelling $U_9$ in
$U_9(252g_\Delta-u)=243\,U_9\widetilde W_9g_\Delta$ yields
$\widetilde W_9g_\Delta=(252g_\Delta-u)/243$. Thus, with
$X=\langle u,g_\Delta\rangle$,
\[
 X=243\langle Q\widetilde W_9g_\Delta,g_\Delta\rangle
   =729\langle\widetilde W_9g_\Delta,g_\Delta\rangle=3(252G-X).
\]
It follows that $X=189G$, and unitarity gives
$\|252g_\Delta-u\|^2=243^2G$, whence $\langle u,u\rangle=90801G$.

In particular, the Gram matrix in the ordered basis
$(h_\Delta,h_{\Delta_3},g_F)$ is
\[
 \begin{pmatrix}
 107G/160 & -13G/38880 & 0\\
 -13G/38880 & G/349920 & 0\\
 0 & 0 & H
 \end{pmatrix}.
\]
For the orthogonal expansion we take the ordered basis
$(g_\Delta,g_\Delta^\perp,g_F)$, where
\begin{equation}
 \label{eq:rc12-orthogonal}
 g_\Delta^\perp=\frac{u-189g_\Delta}{58320}
   =-3h_{\Delta_3}-\frac{g_\Delta}{324},\qquad
 J:=\langle g_\Delta^\perp,g_\Delta^\perp\rangle
   =\frac{17}{1049760}G.
\end{equation}
Since $324g_\Delta^\perp=-h_\Delta-729h_{\Delta_3}$,
equation~\eqref{eq:rc12-product-lifts} becomes
\begin{equation}
 \label{eq:rc12-product}
 102[\theta,\widetilde f]_0=g_F+324g_\Delta^\perp.
\end{equation}
Under $\cS_1^{(12)}$, the second term on the right maps to
$-\Delta-729\Delta_3$. Thus Corollary~\ref{cor:CKZ2.5-level-M}
recovers \eqref{eq:rc12-square} and exhibits the oldform contribution
described in Remark~\ref{rem:level}.

\subsection{The Fourier coefficient sums}

Put $P=\langle f,f\rangle$. For $m\geq1$ and
$g\in S^+_{13/2}(\Gamma_0(12))$ with real Fourier coefficients,
formula~\eqref{eq:ell-nu-level-M} specializes to
\begin{equation}
 \label{eq:rc12-functional}
 \ell_0(g,m)=\frac{315}{2048}\sum_{r\in\Z}
             \frac{c_g(4m+r^2)}{(4m+r^2)^{11/2}},
 \qquad
 \frac{315}{2048}=\frac{\Gamma(11/2)}{8\sqrt{\pi}\,\Gamma(5)}.
\end{equation}
Comparing \eqref{eq:rc12-product} with Theorem~\ref{thm:CKZ2.4-level-M}
and using $324J/102=G/19440$ gives, for every $m\geq1$,
\begin{equation}
 \label{eq:rc12-values}
 \ell_0(g_\Delta,m)=0,\qquad
 \ell_0(g_\Delta^\perp,m)=\frac{a_f(m)}{m^5}\frac{G}{19440P},\qquad
 \ell_0(g_F,m)=\frac{a_f(m)}{m^5}\frac{H}{102P}.
\end{equation}
In particular the sum in \eqref{eq:rc12-functional} vanishes identically
in $m$ for $g=g_\Delta$. For the forms lifting to $\Delta$ and $\Delta_3$,
linearity, \eqref{eq:rc12-old-lifts}, and \eqref{eq:rc12-orthogonal} give
\[
 \ell_0(h_\Delta,m)=-\frac{a_f(m)}{m^5}\frac{G}{240P},
 \qquad
 \ell_0(h_{\Delta_3},m)=-\frac{a_f(m)}{m^5}\frac{G}{58320P}.
\]
The distinction between the two bases matters here. For example,
$\langle h_\Delta,h_\Delta\rangle=107G/160$, but
$\ell_0(h_\Delta,1)=-G/(240P)$. In the basis
$(h_\Delta,h_{\Delta_3},g_F)$ the coordinates are recovered by applying
the inverse of its Gram matrix to the vector of functional values.

The Kohnen--Zagier formula and its square-free level extension
by \cite{Koh85}*{Corollary~1}, with $D=1$, give
\[
 G=\frac{\pi^6\langle\Delta,\Delta\rangle}{120L(6,\Delta)},
 \qquad
 H=\frac{\pi^6\langle F,F\rangle}{240L(6,F)}.
\]
Here $F$ has Fricke eigenvalue $+1$ at $3$, and the factor $2$ in
$240=2\cdot120$ comes from this prime. Combining these identities with the
Rankin--Selberg norm formula, \eqref{eq:rc12-functional}, and
\eqref{eq:rc12-values}, we obtain
\begin{align*}
\sum_{r\in\mathbb Z}\frac{c_{\gd}(4m+r^2)}{(4m+r^2)^{11/2}}&=0, \\
 \sum_{r\in\Z}\frac{c_{g_\Delta^\perp}(4m+r^2)}{(4m+r^2)^{11/2}}
 &=\frac{11}{36450}\frac{a_f(m)}{m^5}
   \frac{L(12,\Sym^2\Delta)}{L(6,\Delta)L(6,\Sym^2 f)},\\
 \sum_{r\in\Z}\frac{c_{g_F}(4m+r^2)}{(4m+r^2)^{11/2}}
 &=\frac{11}{510}\frac{a_f(m)}{m^5}
   \frac{L(12,\Sym^2 F)}{L(6,F)L(6,\Sym^2 f)}.
\end{align*}
Here the symmetric square $L$-functions are in the classical
normalization, including the Euler factors at primes dividing the level. 
The corresponding sums for $h_\Delta$ and $h_{\Delta_3}$
are respectively $-81$ and $-1/3$ times the sum for
$g_\Delta^\perp$.

By numerical computations, we have
\begin{align*}
\ell_0(\gp,1) & \simeq 3.747380597222\times10^{-5}, \\
\ell_0(\gf ,1) & \simeq 0.003631535544471.
\end{align*}

\bibliography{bibliography}
\bibliographystyle{amsplain}

\end{document}